\documentclass[11pt]{amsart}

\calclayout

\usepackage{latexsym,amssymb}
\usepackage{amsmath}
\usepackage{amsthm} 
\usepackage[mathscr]{eucal}
\usepackage{color}
\usepackage{lineno}
\usepackage[abbrev, nobysame]{amsrefs}
\usepackage[T1]{fontenc}
\usepackage[dvipsnames]{xcolor}
\usepackage[pdfpagelabels,colorlinks,linkcolor=NavyBlue,citecolor=ForestGreen,urlcolor=PineGreen]{hyperref}

\usepackage{latexsym}
\usepackage{amssymb}
\usepackage{amsfonts}
\usepackage{enumerate}
\usepackage{mathrsfs}
\usepackage{color}
\usepackage{comment}
\usepackage{mathtools}

\usepackage{kpfonts}

\mathtoolsset{showonlyrefs=true}

\definecolor{refkey}{rgb}{0.9451,0.2706,0.4941}
\definecolor{labelkey}{rgb}{0.9451,0.2706,0.4941}

\newtheorem*{thm*}{Theorem}

\theoremstyle{plain}
\newtheorem{Theorem}{\bf Theorem}[section]
\newtheorem{Lemma}[Theorem]{\bf Lemma}
\newtheorem{Proposition}[Theorem]{\bf Proposition}
\newtheorem{Corollary}[Theorem]{\bf Corollary}
\newtheorem{Remark}[Theorem]{\bf Remark}
\newtheorem{Example}[Theorem]{\bf Example}
\newtheorem{Definition}[Theorem]{\bf Definition}
\newtheorem{Assumption}[Theorem]{\bf Assumption}

\newenvironment{theorem}{\begin{Theorem}$\!\!\!$}{\end{Theorem}}
\newenvironment{lemma}{\begin{Lemma}$\!\!\!$}{\end{Lemma}}
\newenvironment{proposition}{\begin{Proposition}$\!\!\!$}{\end{Proposition}}

\newenvironment{remark}{\begin{Remark}$\!\!\!$}{\end{Remark}}

\newenvironment{definition}{\begin{Definition}$\!\!\!$}{\end{Definition}}

\numberwithin{equation}{section}

\newcommand{\R}{\mathbb{R}}

\newcommand{\cF}{\mathcal{F}}

\newcommand{\di}{\mathop{}\!\mathrm{d}}

\newcommand{\G}{\mathsf{G}}

\DeclareMathOperator{\Dist}{dist}

\def\XXint#1#2#3{{\setbox0=\hbox{$#1{#2#3}{\int}$}
\vcenter{\hbox{$#2#3$}}\kern-.5\wd0}}

\allowdisplaybreaks

\begin{document}

\title[A sharp threshold for the local-in-time solvability]
{A sharp threshold for the local-in-time solvability of\\ the fractional semilinear heat equation \\
at the Fujita critical exponent}

\author[K. Hisa]{Kotaro Hisa}
\address[Kotaro Hisa]{Department of Applied Mathematics, 
Faculty of Science, 
Fukuoka University, 
8-19-1 Nanakuma, Jonan-ku,  Fukuoka 814-0180, Japan}
\email{hisak@fukuoka-u.ac.jp}

\date{}
\subjclass[2020]{35K58, 35A01, 35R11}
\keywords{Fractional semilinear heat equation, Fujita critical exponent, singular
initial data, local-in-time solvability, critical coefficient, optimal singularity}

\begin{abstract}
We study the local-in-time solvability of the Cauchy problem for
$\partial_tu+(-\Delta)^{\theta/2}u=u^{1+\theta/N}$ in $\R^N$,
where $0<\theta\le2$.
For $\kappa\ge0$ and $0<r_0<e^{-1}$, we take
$u(x,0)=\kappa |x|^{-N}[\log(1/|x|)]^{-N/\theta-1}$ for $0<|x|<r_0$
and $u(x,0)=0$ elsewhere.
It is known that a nonnegative local-in-time solution exists for sufficiently
small $\kappa>0$ and that no such solution exists for sufficiently
large $\kappa$. However, the exact value of the threshold $\kappa_*$
has remained unknown.
In this paper we derive an explicit formula for $\kappa_*$ in terms
of the fundamental solution of the linear equation.
We prove that a nonnegative local-in-time solution exists if and only if
$0\le\kappa\le\kappa_*$. 
\end{abstract}
\maketitle

\section{Introduction}

Let $N\ge1$, $0<\theta\le2$, $p>1$, and $T>0$.
In this paper we study the local-in-time solvability of the Cauchy problem
\begin{equation}\label{eq:pde}
 \left\{\begin{aligned}
  \partial_t u+(-\Delta)^{\frac{\theta}{2}}u&=u^p
      &&\text{in }\R^N\times(0,T),\\
  u(\cdot,0)&=\mu &&\text{in }\R^N,
 \end{aligned}\right.
\end{equation}
where $\mu$ is a nonnegative Radon measure on $\R^N$.
Here, $(-\Delta)^{\theta/2}$ denotes the fractional Laplacian, i.e.,
the pseudo-differential operator with Fourier multiplier $|\xi|^\theta$.
We assume that all solutions are nonnegative.

For $z\in\R^N$ and $r>0$, set $B(z,r):=\{x\in\R^N; |x-z|<r\}$.
For $A\subset\R^N$, let $\chi_A$ denote the characteristic function of $A$.
We understand $f\chi_A$ to be the extension of $f|_A$ by zero outside $A$.

The solvability of problem~\eqref{eq:pde} has been studied extensively
since the pioneering work of Fujita~\cite{F}
(see also \cite{QS} for $\theta=2$).
We denote by $p_F:=1+\theta/N$ the Fujita critical exponent.
It is well known from Fujita's work and the subsequent works of
Hayakawa~\cite{H}, Sugitani~\cite{S}, and Kobayashi--Sirao--Tanaka~\cite{KST}
that problem~\eqref{eq:pde} possesses no global-in-time solutions
if $1<p\le p_F$ and $\mu\not\equiv0$,
whereas, if $p>p_F$, then problem~\eqref{eq:pde} possesses
a global-in-time solution for suitable nontrivial initial data.

As for the local-in-time solvability, Baras and Pierre~\cite{BP} obtained
necessary conditions on $\mu$ in the case of $\theta=2$.
Subsequently, the author of this paper and Ishige~\cite{HI18}*{Theorem~1.1 and Lemma~2.4}
extended these results to the fractional case $0<\theta<2$.
More precisely, the following necessary conditions are known for
$0<\theta\le2$.

\begin{theorem}\label{Theorem:HI18}
Let $N\ge1$, $0<\theta\le2$, $p>1$, and $0<T<\infty$.
Suppose that problem~\eqref{eq:pde} possesses a nonnegative solution in $\R^N\times(0,T)$.
Then there exists a constant $\gamma>0$ depending only on $N$, $\theta$,
and $p$ such that
\begin{align*}
 &\sup_{z\in\R^N}\mu(B(z,T^{\frac{1}{\theta}}))
 \le\gamma T^{\frac{N}{\theta}-\frac{1}{p-1}}
 &&\text{if }1<p<p_F,\\*
 &\sup_{z\in\R^N}\mu(B(z,\sigma))
 \le\gamma\left[\log\left(e+\frac{T^{\frac{1}{\theta}}}{\sigma}\right)
                  \right]^{-\frac{N}{\theta}}
 &&\text{if }p=p_F,\quad 0<\sigma<T^{\frac{1}{\theta}},\\*
 &\sup_{z\in\R^N}\mu(B(z,\sigma))
 \le\gamma\sigma^{N-\frac{\theta}{p-1}}
 &&\text{if }p>p_F,\quad 0<\sigma<T^{\frac{1}{\theta}}.
\end{align*}
\end{theorem}

Let $p\ge p_F$ and fix $0<r_0<e^{-1}$.
We consider the initial data
\begin{equation}\label{eq:profile-data}
 \mu(x)=\kappa\Phi(x)\qquad (x\in\R^N\setminus\{0\},\ \kappa\ge0),
\end{equation}
where  
\[
 \Phi(x):=
 \begin{cases}
 \displaystyle
 |x|^{-N}\left[\log\frac{1}{|x|}\right]^{-\frac{N}{\theta}-1}
 \chi_{B(0,r_0)}(x)
     &\text{if }p=p_F,\\[5pt]
 \displaystyle
 |x|^{-\frac{\theta}{p-1}}
     &\text{if }p>p_F,
 \end{cases}
\]
for $x\in\R^N\setminus\{0\}$.
By Theorem~\ref{Theorem:HI18} and \cites{HI18, IIK25,IKO26, IM, KY31, Mi21, MS, RS40, TY, To},
we have the following for~\eqref{eq:profile-data}.
\begin{itemize}
\item[(a)] If $\kappa>0$ is sufficiently large, then
problem~\eqref{eq:pde} possesses no local-in-time solutions.
\item[(b)] If $\kappa>0$ is sufficiently small, then
problem~\eqref{eq:pde} possesses a local-in-time solution.
Furthermore, if $p>p_F$, then the solution can be taken to be global in time.
\end{itemize}

It follows from Theorem~\ref{Theorem:HI18}, (a), and (b) that,
up to a multiplicative constant, $\Phi$ has the strongest possible
singularity at the origin in terms of the order of
$\mu(B(0,r))$ as $r\to0^+$ among the initial data for which
problem~\eqref{eq:pde} is locally solvable.
We call such a singularity in the initial data
an \emph{optimal singularity} for the local-in-time solvability
of problem~\eqref{eq:pde}.
For related results for  optimal singularities, see 
\cites{BP, BH, H25,  HI18, HI25, HIT23, HK, IIK25, IKO26, RS40, TY, To}.

For $p\ge p_F$, we set
\begin{equation}\label{eq:threshold-C}
 \kappa_*(p):=\sup\bigl\{\kappa\ge0;
 \text{problem~\eqref{eq:pde} with }\mu=\kappa\Phi
 \text{ possesses a local-in-time solution}\bigr\}.
\end{equation}
By (a) and (b), we have $0<\kappa_*(p)<\infty$ for every $p\ge p_F$.
However, the exact value of $\kappa_*(p)$ remains unknown in the case of $p=p_F$.
In this paper we focus on this case and derive an explicit
formula for $\kappa_*(p_F)$.
Furthermore, we prove that problem~\eqref{eq:pde} is locally solvable
for $\mu=\kappa_*(p_F)\Phi$, thereby completely determining
the optimal singularity at the origin.

Accordingly, throughout the rest of this paper we assume that
\begin{equation}\label{eq:data}
 \begin{aligned}
 &p=p_F=1+\frac{\theta}{N},\qquad
 \kappa\ge0,\qquad 0<T<r_0^\theta<e^{-\theta},\\
 &\mu(x)=\kappa\Phi(x)
 =\kappa|x|^{-N}
 \left[\log\frac{1}{|x|}\right]^{-\frac{N}{\theta}-1}
 \chi_{B(0,r_0)}(x)
 \qquad (x\in\R^N\setminus\{0\}).
 \end{aligned}
\end{equation}
Since we are primarily concerned with the existence and nonexistence
of local-in-time solutions of problem~\eqref{eq:pde},
we may assume without loss of generality that $T<r_0^\theta$.

For $\theta=2$, Torebek~\cite{To}*{Theorems~B(d), C, and D(b)}
studied the homogeneous Dirichlet problem in a smooth bounded domain
$\Omega\subset\R^N$ containing the origin, with $\mu=\kappa\Phi$ and
\[
 0<r_0\le\min\left\{
 e^{-\frac{3}{2}-\frac{1}{N}},
 \Dist(0,\partial\Omega)\right\}.
\]
He proved the existence of a critical coefficient $A_c>0$ for the local-in-time
solvability and obtained an upper bound for $A_c$ depending only on $N$
by estimating the life span of solutions.
He also proved that the solutions $u_n$ with nonlinearity
$\min\{u_n^p,n\}$ satisfy
\[
 \lim_{n\to\infty}u_n(x,t)=\infty
 \qquad (x\in\Omega,\ t>0,\ \kappa>A_c).
\]

Let $\omega_{N-1}$ denote the surface area of the unit sphere in $\R^N$,
where $\omega_0=2$.
By \eqref{eq:profile-data} and \eqref{eq:data}, putting $\xi=\log(1/s)$,
we obtain
\begin{equation}\label{eq:mass}
 \begin{aligned}
 \int_{B(0,r)}\kappa\Phi(x)\,\di x
 &=\omega_{N-1}\kappa\int_0^r
   \left[\log\frac{1}{s}\right]^{-\frac{N}{\theta}-1}\frac{\di s}{s}\\
 &=\omega_{N-1}\kappa\int_{\log\frac{1}{r}}^\infty
       \xi^{-\frac{N}{\theta}-1}\,\di\xi
 =\frac{\theta\omega_{N-1}\kappa}{N}
   \left[\log\frac{1}{r}\right]^{-\frac{N}{\theta}}
 \end{aligned}
\end{equation}
for $\kappa\ge0$ and $0<r\le r_0$.
In particular, $\kappa\Phi\in L^1(\R^N)$ for all $\kappa\ge0$.

Before stating our main result, we formulate the definition of solutions
of problem~\eqref{eq:pde} for $p>1$ and a nonnegative Radon measure $\mu$ on $\R^N$.
Let $G_\theta$ be the fundamental solution of
$\partial_t u+(-\Delta)^{\theta/2}u=0$ in $\R^N\times(0,\infty)$ and set
\[
 [\G(t)\mu](x):=\int_{\R^N}G_\theta(x-y,t)\,\di\mu(y)
 \qquad(x\in\R^N,\ t>0).
\]
For a nonnegative measurable function $f$ on $\R^N$, we write
$[\G(t)f](x)$ for the same integral with $f(y)\,\di y$ in place of $\di\mu(y)$.

\begin{definition}
Let $u$ be a nonnegative measurable function in $\R^N\times(0,T)$.
We say that $u$ is a {solution} of problem~\eqref{eq:pde} in $\R^N\times(0,T)$ if
\begin{equation}\label{eq:solution}
 \infty>u(x,t)=[\G(t)\mu](x)
 +\int_0^t[\G(t-s)u(\cdot,s)^p](x)\,\di s
\end{equation}
for almost all (a.a. in short) $(x,t)\in\R^N\times(0,T)$.
We call $u$ a {supersolution} in $\R^N\times(0,T)$ if \eqref{eq:solution} holds with
$\ge$ in place of $=$ for a.a. $(x,t)\in\R^N\times(0,T)$.
A solution $u$ is {minimal} if $u\le v$ for a.a. $(x,t)\in\R^N\times(0,T)$
for every solution $v$ of the same problem
in $\R^N\times(0,T)$.
\end{definition}

By \cite{HI18}*{Lemma~2.4}, every solution $u$ satisfies the initial
condition in the sense that
\[
 \operatorname*{ess\,lim}_{t\to0^+}
 \int_{\R^N}u(x,t)\varphi(x)\,\di x
 =\int_{\R^N}\varphi(x)\,\di\mu(x)
 \qquad(\varphi\in C_c(\R^N)).
\]
We say that problem~\eqref{eq:pde} is \emph{locally solvable} if it possesses a solution for some $T>0$.

Now we are ready to state our main result.

\begin{theorem}\label{th:main}
Let $N\ge1$ and $0<\theta\le2$.
Assume \eqref{eq:data}. Set
\begin{equation}\label{eq:astar}
 I_\theta:=\int_{\R^N}G_\theta(y,1)^p\,\di y,\qquad
 \kappa_*:=\frac{N}{(N+\theta)\omega_{N-1}}
             \left(\frac{N}{\theta^2pI_\theta}\right)^{\frac{N}{\theta}} .
\end{equation}
Then $\kappa_*(p_F)=\kappa_*$, and problem~\eqref{eq:pde} is locally
solvable if and only if $0\le\kappa\le\kappa_*$.
Furthermore, for every $0\le\kappa\le\kappa_*$ and all sufficiently
small $T>0$, problem~\eqref{eq:pde} possesses a minimal solution
$u_\kappa$ in $\R^N\times(0,T)$ satisfying
\begin{equation}\label{eq:trace}
 \lim_{t\to0^+}\|u_\kappa(\cdot,t)-\kappa\Phi\|_{L^1(\R^N)}=0 .
\end{equation}
\end{theorem}

Thus, in the Fujita critical case, we have determined the optimal
singularity at the origin, including its sharp coefficient.
Note that $\kappa_*$ is independent of  the cut-off radius $r_0$.

\begin{remark}
In certain special cases, the value of $\kappa_*$ can be expressed as follows.
\begin{itemize}
    \item[(i)] For $\theta=2$, one has $G_2(x,1)=(4\pi)^{-N/2}e^{-|x|^2/4}$
for $x\in\R^N$. Since $Np=N+2$, by \eqref{eq:astar} we obtain
\begin{equation}\label{eq:gaussvalue}
 \begin{aligned}
 I_2&=(4\pi)^{-\frac{Np}{2}}
       \int_{\R^N}e^{-\frac{p|x|^2}{4}}\,\di x
     =(4\pi)^{-\frac{Np}{2}}\left(\frac{4\pi}{p}\right)^{\frac{N}{2}}
     =\frac{1}{4\pi p^{\frac{N}{2}}},\\
 \kappa_*&=\frac{N}{(N+2)\omega_{N-1}}
     \left(\frac{N}{4pI_2}\right)^{\frac{N}{2}}
 =\frac{N}{(N+2)\omega_{N-1}}
    \left[N\pi\left(1+\frac{2}{N}\right)^{\frac{N}{2}-1}\right]^{\frac{N}{2}} .
 \end{aligned}
\end{equation}
In particular, for $N=2$ one has $\kappa_*=\pi/\omega_1=1/2$ by \eqref{eq:gaussvalue}.
\item[(ii)] For $N=\theta=1$ we have $p=2$. By Fourier inversion, for $x\in\R$,
\[
 G_1(x,1)=\frac{1}{\pi}\int_0^\infty e^{-r}\cos(xr)\,\di r
 =\frac{1}{\pi(1+x^2)},\qquad
 I_1=\frac{1}{\pi^2}\int_{\R}\frac{\di x}{(1+x^2)^2}
 =\frac{1}{2\pi}.
\]
Since $\omega_0=2$, it follows from \eqref{eq:astar} that $\kappa_*=\pi/4$.
\end{itemize}
\end{remark}

We briefly describe the proof of Theorem~\ref{th:main}.
In \cite{HI18}*{Lemmas~3.2 and~3.3}, the author of this paper and Ishige
estimated solutions from below in terms of the fundamental solution $G_\theta$
and the local mass of the solutions to obtain necessary
conditions for the local-in-time solvability of
problem~\eqref{eq:pde}.
To determine the exact value of the critical coefficient,
we need more precise estimates for the two terms on the right-hand side of \eqref{eq:solution}.

In Section~\ref{sec:gauss} we introduce self-similar variables
and estimate the difference
\[
 [\G(t)\mu](x)
 -\mu(B(0,t^{\frac{1}{\theta}}))G_\theta(x,t).
\]
Furthermore, to estimate the nonlinear term in
\eqref{eq:solution}, we establish a weighted estimate
for integrals involving the difference
$G_\theta(x-y,t-s)-G_\theta(x,t)$.
A similar argument with Gaussian weights can be found,
for instance, in Torebek~\cite{ToZero}*{Lemma~2.1(b)}
in the case $\theta=2$.
Here, we employ a polynomial weight to treat
both cases $0<\theta<2$ and $\theta=2$ in a unified manner.

In Section~\ref{sec:nec} we use these estimates to show that,
if problem~\eqref{eq:pde} with \eqref{eq:data}
possesses a local-in-time solution, then
\[
 \omega_{N-1}\kappa\le\frac{N}{\theta}c-\theta I_\theta c^p
 \qquad\text{for some }c\ge0.
\]
We thus obtain an upper bound for $\kappa$ by maximizing
the right-hand side over $c\ge0$.
In Section~\ref{sec:exist} we construct a supersolution for
\[
 \kappa=\frac{1}{\omega_{N-1}}
 \max_{c\ge0}\left\{\frac{N}{\theta}c-\theta I_\theta c^p\right\}.
\]
In this way we determine the exact value of $\kappa_*(p_F)$
defined by~\eqref{eq:threshold-C}, which coincides with
$\kappa_*$ in~\eqref{eq:astar}.
Finally, in Section~\ref{sec:main-proof} we complete the proof
of Theorem~\ref{th:main} by comparison and prove~\eqref{eq:trace}.
\section{Preliminaries}\label{sec:gauss}

In what follows, $C$ denotes a positive constant which may vary from
line to line. Unless otherwise stated, $C$ depends at most on $N$,
$\theta$, and $r_0$.
For nonnegative functions $f_1$ and $f_2$, we write
$f_1\lesssim f_2$ if there exists a constant $C>0$ such that
$f_1(\eta)\le Cf_2(\eta)$ for all admissible values of $\eta$
and 
$f_1\sim f_2$ if $f_1\lesssim f_2$ and $f_2\lesssim f_1$.

We first recall some properties of the fundamental solution
$G_\theta$ (see \cite{HI18}*{Section~2}).
Let $N\ge 1$ and $0<\theta\le 2$. 
The fundamental solution $G_\theta$ is a positive and smooth function in $\R^N\times(0,\infty)$
and it is represented by
\begin{equation}\label{eq:gaussian}
 G_\theta(x,t)=
 \begin{cases}
 \displaystyle
 (4\pi t)^{-\frac{N}{2}}e^{-\frac{|x|^2}{4t}}
 &\text{if } \theta=2,\\[5pt]
 \displaystyle
 \int_0^\infty f_{t,\frac{\theta}{2}}(s)\,(4\pi s)^{-\frac{N}{2}}
 e^{-\frac{|x|^2}{4s}}\,\di s
 &\text{if } 0<\theta<2,
 \end{cases}
\end{equation}
where $f_{t,\theta/2}$ is a nonnegative function on $[0,\infty)$ defined by
\[
 f_{t,\frac{\theta}{2}}(s)=\frac{1}{2\pi i}\int_{\sigma-i\infty}^{\sigma+i\infty}
 e^{zs-tz^{\frac{\theta}{2}}}\,\di z
 \qquad(\sigma>0,\ t>0).
\]
See \cite{Y}*{Chapter~IX, Section~11}. 
Furthermore, $G_\theta$ has the following properties,
\begin{align}
 &G_\theta(x,t)=t^{-\frac{N}{\theta}}
 G_\theta\left(t^{-\frac{1}{\theta}}x,1\right),\label{eq:self}\\
 &C^{-1}(1+|x|)^{-N-\theta}\le G_\theta(x,1)\le C(1+|x|)^{-N-\theta}
 \quad\text{if }0<\theta<2,\label{eq:kernel-decay}\\
 &G_\theta(\cdot,1)\text{ is radially symmetric and }
 G_\theta(x,1)\le G_\theta(y,1)\text{ if }|x|\ge |y|,\notag\\
 &G_\theta(x,t)=\int_{\R^N}G_\theta(x-y,t-s)G_\theta(y,s)\,\di y,
 \notag\\
 &\int_{\R^N}G_\theta(x,t)\,\di x=1,\label{eq:kernel-mass}
\end{align}
for all $x$, $y\in\R^N$ and $0<s<t$
(see, e.g., \cites{BSS,S}).

By \eqref{eq:gaussian} we have the same upper bound~\eqref{eq:kernel-decay} for $\theta=2$ and
$x\in\R^N$. Thus, by \eqref{eq:self} we obtain
\begin{equation}\label{eq:kernel-upper}
 G_\theta(x,t)
 \lesssim\frac{t^{-\frac{N}{\theta}}}
          {(1+t^{-\frac{1}{\theta}}|x|)^{N+\theta}}
 =\frac{t}{(t^{\frac{1}{\theta}}+|x|)^{N+\theta}}
\end{equation}
for $0<\theta\le2$, $x\in\R^N$, and $t>0$.
In particular, by \eqref{eq:kernel-mass} and \eqref{eq:kernel-upper}, 
\[
 0<I_\theta
 \le\|G_\theta(\cdot,1)\|_{L^\infty(\R^N)}^{p-1}\int_{\R^N}G_\theta(x,1)\,\di x
 =\|G_\theta(\cdot,1)\|_{L^\infty(\R^N)}^{p-1}<\infty
\]
for $0<\theta\le2$.
For the spatial and time derivatives we use
\cite{IKM}*{(2.2) and Lemma~2.1}, respectively and  have
\begin{equation}\label{eq:derivatives}
 |\nabla_xG_\theta(x,t)|\lesssim{(1+|x|)^{-N-\theta-1}},
 \qquad
 |\partial_tG_\theta(x,t)|\lesssim{(1+|x|)^{-N-\theta}},
\end{equation}
for $0<\theta<2$,
$x\in\R^N$, and $1/2\le t\le1$.
By \eqref{eq:gaussian} we have
\[
 \nabla_xG_2=-\frac{x}{2t}G_2,\qquad
 \partial_t G_2=\left(\frac{|x|^2}{4t^2}-\frac{N}{2t}\right)G_2
\]
for $\theta=2$, $x\in\R^N$, and $t>0$,
so that \eqref{eq:derivatives} also holds for $\theta=2$, $x\in\R^N$,
and $1/2\le t\le1$.

Let $u$ be a solution of problem \eqref{eq:pde} in $\R^N\times(0,T)$.
We introduce the self-similar variables associated with
the scaling property \eqref{eq:self} of the fundamental solution.
For $x\in\R^N$ and $0<t<T$, set
\begin{equation}\label{eq:vars}
 \eta=t^{-\frac{1}{\theta}}x,\qquad
 \tau=\frac{1}{\theta}\log\frac{1}{t},\qquad
 U(\eta,\tau)=t^{\frac{N}{\theta}}u(x,t).
\end{equation}
For $0<s<t<T$, set
\[
 \sigma=\frac{1}{\theta}\log\frac{1}{s},\qquad
 \lambda=\left(\frac{s}{t}\right)^{\frac{1}{\theta}}=e^{\tau-\sigma}.
\]
Since $0<T<r_0^\theta$, we have
\begin{equation}\label{eq:time-range}
 \sigma>\tau>\tau_0:=\frac{1}{\theta}\log\frac{1}{T}
 >\log\frac{1}{r_0}>1,\qquad 0<\lambda<1,
\end{equation}
for $0<s<t<T$.
Since $s^{1/\theta}=\lambda t^{1/\theta}$ and $t-s=t(1-\lambda^\theta)$,
by \eqref{eq:self} we obtain
\begin{equation}\label{eq:scale}
 \begin{aligned}
 t^{\frac{N}{\theta}} G_\theta(t^{\frac{1}{\theta}}\eta-y,t)&=G_\theta(\eta-e^{\tau}y,1),\\
 t^{\frac{N}{\theta}} 
 G_\theta(t^{\frac{1}{\theta}}\eta-s^{\frac{1}{\theta}}z,t-s)
     &=G_\theta(\eta-\lambda z,1-\lambda^\theta).
 \end{aligned}
\end{equation}
for $\eta,y,z\in\R^N$ and $0<s<t<T$.
For $y=s^{1/\theta}z$ and $0<s<t<T$, by
\eqref{eq:vars} and $N(p-1)=\theta$ we have
\begin{equation}\label{eq:measure}
 \begin{aligned}
 u(y,s)^p\,\di y
 &=s^{-\frac{Np}{\theta}}U(z,\sigma)^p s^{\frac{N}{\theta}}\,\di z
 =\frac{1}{s}U(z,\sigma)^p\,\di z,\\
 \frac{\di s}{s}&=-\theta\,\di\sigma,\qquad
 s\in(0,t)\ \Longleftrightarrow\ \sigma\in(\tau,\infty).
 \end{aligned}
\end{equation}
Multiplying \eqref{eq:solution} with $\mu = \kappa\Phi$ at $x=t^{1/\theta}\eta$ by $t^{N/\theta}$
and applying \eqref{eq:scale} and \eqref{eq:measure}, we obtain
\begin{equation}\label{eq:resc}
 \begin{aligned}
 U(\eta,\tau)
 &=\int_{\R^N}G_\theta(\eta-e^\tau z,1)\kappa\Phi(z)\,\di z
 +\theta\int_\tau^\infty\int_{\R^N}
   G_\theta(\eta-e^{\tau-\sigma}z,1-e^{\theta(\tau-\sigma)})
   U(z,\sigma)^p\,\di z\di\sigma
 \end{aligned}
\end{equation}
for a.a.
$(\eta,\tau)\in\R^N\times(\tau_0,\infty)$.

We shall use a weight $(1+|\eta|)^{-\ell}$ with $\ell<N$ to estimate
the linear term in \eqref{eq:resc}. For the nonlinear term we need
$(1+|\eta|)^{-\ell p}$ to be integrable on $\R^N$. For $N\ge1$,
$0<\theta\le2$, and $p=1+\theta/N$, we take
\begin{equation}\label{eq:weight}
 \ell=\frac{2N+\theta}{2p},\qquad
 N-\ell=\frac{\theta}{2p}>0,\qquad \ell p-N=\frac{\theta}{2}>0 .
\end{equation}
We first identify the contribution of the mass of $\kappa\Phi$ in
$B(0,e^{-\tau})$ to the first integral in \eqref{eq:resc}.

\begin{lemma}
There exists $C>0$ depending only on $N$ and $\theta$ such that
\begin{equation}
\label{eq:linear}
 \left|\int_{\R^N}G_\theta(\eta-e^{\tau}z,1)\kappa\Phi(z)\,\di z
 -\frac{\theta\omega_{N-1}\kappa}{N}\tau^{-\frac{N}{\theta}}G_\theta(\eta,1)\right|
 \le \frac{C\kappa \tau^{-\frac{N}{\theta}-1}}{(1+|\eta|)^\ell}
\end{equation}
for every $\kappa\ge0$, $\eta\in\R^N$, and $\tau\ge\log(1/r_0)$.
\end{lemma}

\begin{proof}
For $\kappa\ge0$, $\eta\in\R^N$, and $\tau\ge\log(1/r_0)$,
we have $e^{-\tau}\le r_0$. By \eqref{eq:mass},
\begin{equation}\label{eq:linsplit}
 \begin{aligned}
 &\int_{\R^N}G_\theta(\eta-e^\tau z,1)\kappa\Phi(z)\,\di z
 -\frac{\theta\omega_{N-1}\kappa}{N}\tau^{-\frac{N}{\theta}}G_\theta(\eta,1)\\
 &=\int_{|z|<e^{-\tau}}
 [G_\theta(\eta-e^\tau z,1)-G_\theta(\eta,1)]\kappa\Phi(z)\,\di z
 +\int_{e^{-\tau}\le|z|<r_0}G_\theta(\eta-e^\tau z,1)\kappa\Phi(z)\,\di z .
 \end{aligned}
\end{equation}
For $\eta\in\R^N$ and $|v|\le1$ we have
$1+|\eta|\le 1+|\eta-v|+|v|\le 2(1+|\eta-v|)$.
Thus, by \eqref{eq:derivatives} and \eqref{eq:weight}, for $\eta\in\R^N$,
$|v|\le1$, and $1/2\le b\le1$ we obtain
\begin{equation}
\label{eq:shift}
 |\nabla_x G_\theta(\eta-v,b)|+|\partial_t G_\theta(\eta-v,b)|
 \lesssim (1+|\eta-v|)^{-N-\theta}
 \lesssim (1+|\eta|)^{-\ell}.
\end{equation}
We apply
\eqref{eq:shift} with $v=qe^\tau z$, $0\le q\le1$, and $b=1$ to obtain
\begin{equation}\label{eq:lin-shift}
 \begin{aligned}
 &|G_\theta(\eta-e^\tau z,1)-G_\theta(\eta,1)|
 =\left|-e^\tau\int_0^1 z\cdot\nabla_xG_\theta(\eta-qe^\tau z,1)\,\di q\right|
 \lesssim \frac{e^\tau |z|}{(1+|\eta|)^\ell}
 \end{aligned}
\end{equation}
for $\eta\in\R^N$, $\tau\ge\log(1/r_0)$, and $|z|<e^{-\tau}$.
By \eqref{eq:data} and \eqref{eq:lin-shift}, using polar coordinates
and putting $\xi=\log(1/r)$, we obtain
\begin{equation}\label{eq:linear-inner}
 \begin{aligned}
 \left|\int_{|z|<e^{-\tau}}[G_\theta(\eta-e^\tau z,1)-G_\theta(\eta,1)]
           \kappa\Phi(z)\,\di z\right|
 &\lesssim \frac{\kappa e^\tau}{(1+|\eta|)^\ell}
       \int_0^{e^{-\tau}}\left[\log\frac{1}{r}\right]^{-\frac{N}{\theta}-1}\,\di r\\
 &=\frac{\kappa}{(1+|\eta|)^\ell}
       \int_\tau^\infty e^{\tau-\xi}\xi^{-\frac{N}{\theta}-1}\,\di\xi\\
 &\lesssim \frac{\kappa\tau^{-\frac{N}{\theta}-1}}{(1+|\eta|)^\ell},
 \end{aligned}
\end{equation}
for $\kappa\ge0$, $\eta\in\R^N$,
and $\tau\ge\log(1/r_0)$.

In the second integral in \eqref{eq:linsplit} we put $v=e^\tau z$,
so that $\di z=e^{-N\tau}\di v$.
By \eqref{eq:data} and \eqref{eq:weight} we have
\begin{equation}\label{eq:outer-density}
 \begin{aligned}
 (1+|v|)^\ell e^{-N\tau}\kappa\Phi(e^{-\tau}v)
 =\frac{\kappa(1+|v|)^\ell}
          {|v|^N(\tau-\log|v|)^{\frac{N}{\theta}+1}}
 &\lesssim \kappa |v|^{\ell-N}
          (\tau-\log|v|)^{-\frac{N}{\theta}-1}\\
 &\lesssim \kappa
 \begin{cases}
 \tau^{-\frac{N}{\theta}-1}
 & (|v|\le e^{\frac{\tau}{2}}),\\
 e^{-\frac{(N-\ell)\tau}{2}}
 \left[\log\frac{1}{r_0}\right]^{-\frac{N}{\theta}-1}
 & (|v|>e^{\frac{\tau}{2}})
 \end{cases}\\
 &\lesssim \kappa\tau^{-\frac{N}{\theta}-1}.
 \end{aligned}
\end{equation}
for $\kappa\ge0$,
$\tau\ge\log(1/r_0)$, and $1\le |v|<e^\tau r_0$.
Since $N-\ell>0$ by \eqref{eq:weight}, we have
$e^{-(N-\ell)\tau/2}\lesssim \tau^{-N/\theta-1}$ for all $\tau>0$.
By \eqref{eq:outer-density}, 
\begin{equation}\label{eq:linear-outer}
 \begin{aligned}
 \int_{e^{-\tau}\le |z|<r_0}
 G_\theta(\eta-e^\tau z,1)\kappa\Phi(z)\,\di z
 &=\int_{1\le |v|<e^\tau r_0}
 G_\theta(\eta-v,1)e^{-N\tau}\kappa\Phi(e^{-\tau}v)\,\di v\\
 &=\int_{1\le |v|<e^\tau r_0}
 \frac{G_\theta(\eta-v,1)}{(1+|v|)^\ell}
(1+|v|)^\ell e^{-N\tau}\kappa\Phi(e^{-\tau}v)
 \,\di v\\
 &\lesssim \kappa\tau^{-\frac{N}{\theta}-1}
 \int_{1\le |v|<e^\tau r_0}
 \frac{G_\theta(\eta-v,1)}{(1+|v|)^\ell}\,\di v\\
 &\le \kappa\tau^{-\frac{N}{\theta}-1}
 \int_{\R^N}
 \frac{G_\theta(\eta-v,1)}{(1+|v|)^\ell}\,\di v .
 \end{aligned}
\end{equation}
for $\kappa\ge0$, $\eta\in\R^N$, and $\tau\ge\log(1/r_0)$.
For the last integral in \eqref{eq:linear-outer} we use the estimate
\begin{equation}\label{eq:conv}
 \int_{\R^N}\frac{G_\theta(\eta-v,b)}{(1+|v|)^\ell}\,\di v
 \lesssim (1+|\eta|)^{-\ell}\qquad(\eta\in\R^N,\ 0<b\le1).
\end{equation}
Indeed, by \eqref{eq:kernel-mass} we have
\[
 \int_{\R^N}\frac{G_\theta(\eta-v,b)}{(1+|v|)^\ell}\,\di v
 \le\int_{\R^N}G_\theta(\eta-v,b)\,\di v=1
 \lesssim(1+|\eta|)^{-\ell}
\]
for $|\eta|\le2$ and $0<b\le1$.
For $|\eta|>2$ and $v\in\R^N$ we use
\[
 |\eta-v|\ge\frac{|\eta|}{2}\quad\left(|v|\le\frac{|\eta|}{2}\right),
 \qquad
 1+|\eta|\le2(1+|v|)\quad\left(|v|>\frac{|\eta|}{2}\right).
\]
By \eqref{eq:kernel-mass}, \eqref{eq:kernel-upper}, and \eqref{eq:weight} 
we obtain
\[
 \begin{aligned}
 \int_{\R^N}\frac{G_\theta(\eta-v,b)}{(1+|v|)^\ell}\,\di v
 &\lesssim\frac{b}{|\eta|^{N+\theta}}
       \int_0^{\frac{|\eta|}{2}}r^{N-1-\ell}\,\di r
 +(1+|\eta|)^{-\ell}
     \int_{|v|>\frac{|\eta|}{2}}G_\theta(\eta-v,b)\,\di v\\
 &\lesssim 
        |\eta|^{-\theta-\ell}+
        (1+|\eta|)^{-\ell}
 \lesssim (1+|\eta|)^{-\ell}
 \end{aligned}
\]
for $|\eta|>2$ and $0<b\le1$.
By \eqref{eq:linsplit}, \eqref{eq:linear-inner}, and \eqref{eq:linear-outer},
applying \eqref{eq:conv} with $b=1$, we obtain
\[
 \begin{aligned}
 &\left|\int_{\R^N}G_\theta(\eta-e^\tau z,1)\kappa\Phi(z)\,\di z
  -\frac{\theta\omega_{N-1}\kappa}{N}\tau^{-\frac{N}{\theta}}G_\theta(\eta,1)\right|\\
 &\lesssim \kappa\tau^{-\frac{N}{\theta}-1}
 \left[\frac{1}{(1+|\eta|)^\ell}
       +\int_{\R^N}\frac{G_\theta(\eta-v,1)}{(1+|v|)^\ell}\,\di v\right]
 \lesssim\frac{\kappa\tau^{-\frac{N}{\theta}-1}}{(1+|\eta|)^\ell}
 \end{aligned}
\]
for $\kappa\ge0$,
$\eta\in\R^N$, and $\tau\ge\log(1/r_0)$.
This proves \eqref{eq:linear}.
\end{proof}

For the second integral in \eqref{eq:resc}, we estimate the error
in replacing $G_\theta(\eta-\lambda z,1-\lambda^\theta)$ by $G_\theta(\eta,1)$.
See \cite{ToZero}*{Lemma~2.1(b)} for a related estimate with
Gaussian weights when $\theta=2$ and \cite{IKM}*{Lemma~2.2} for
estimates of the spatial Taylor remainder in integral norms.
Here, we need a pointwise estimate with the weight $(1+|\eta|)^\ell$.

\begin{lemma}\label{lm:sem}
Let $g$ be a measurable function on $\R^N$ such that
$|g(z)|\le(1+|z|)^{-\ell p}$ for a.a. $z\in\R^N$.
Then there exists $C>0$ depending only on $N$ and $\theta$ such that
\begin{equation}\label{eq:proj}
 \left|\int_{\R^N}
 [G_\theta(\eta-\lambda z,1-\lambda^\theta)-G_\theta(\eta,1)]g(z)\,\di z\right|
 \le \frac{C\lambda^{\frac{\theta}{4}}}{(1+|\eta|)^\ell}
\end{equation}
for all $\eta\in\R^N$ and $0<\lambda<1$.
\end{lemma}

\begin{proof}
We first consider $0<\lambda\le2^{-1/\theta}$.
For $\eta\in\R^N$, $0<\lambda\le2^{-1/\theta}$, and $|\lambda z|\le1$,
we have
\begin{equation}\label{eq:path}
 \begin{aligned}
 G_\theta(\eta-\lambda z,1-\lambda^\theta)-G_\theta(\eta,1)
 &=\int_0^1\frac{\di}{\di q}G_\theta(\eta-q\lambda z,1-q\lambda^\theta)\,\di q\\
 &=-\int_0^1
 (\lambda z\cdot\nabla_x G_\theta+\lambda^\theta\partial_t G_\theta)
       (\eta-q\lambda z,1-q\lambda^\theta)\,\di q .
 \end{aligned}
\end{equation}
For $0<\lambda\le2^{-1/\theta}$, $|\lambda z|\le1$, and $0\le q\le1$,
\[
 |q\lambda z|\le1,\qquad
 \frac{1}{2}\le1-\lambda^\theta\le 1-q\lambda^\theta\le1 .
\]
Applying \eqref{eq:shift} to \eqref{eq:path} with $v=q\lambda z$ and
$b=1-q\lambda^\theta$, we obtain
\begin{equation}\label{eq:pointwise}
 \begin{aligned}
 |G_\theta(\eta-\lambda z,1-\lambda^\theta)-G_\theta(\eta,1)|
 \lesssim \frac{(|\lambda z|+\lambda^\theta)}{(1+|\eta|)^\ell}
 \le \frac{\lambda^{\frac{\theta}{4}}(1+|z|^{\frac{\theta}{4}})}
            {(1+|\eta|)^\ell}.
 \end{aligned}
\end{equation}
for $\eta\in\R^N$,
$0<\lambda\le2^{-1/\theta}$, and $|\lambda z|\le1$.
Here, $|\lambda z|\le|\lambda z|^{\theta/4}$ for $|\lambda z|\le1$
since $0<\theta\le2$. By \eqref{eq:weight},
$N-1+\theta/4-\ell p=-1-\theta/4$.
Thus, by \eqref{eq:pointwise} and the assumption on $g$ we have
\begin{equation}\label{eq:ell}
 \begin{aligned}
 &\int_{|\lambda z|\le1}
 |G_\theta(\eta-\lambda z,1-\lambda^\theta)-G_\theta(\eta,1)|\,|g(z)|\,\di z\\
 &\lesssim\frac{\lambda^{\frac{\theta}{4}}}{(1+|\eta|)^\ell}
     \int_{\R^N}\frac{1+|z|^{\frac{\theta}{4}}}{(1+|z|)^{\ell p}}\,\di z
 \lesssim\frac{\lambda^{\frac{\theta}{4}}}{(1+|\eta|)^\ell}
        \left(1+\int_1^\infty r^{-1-\frac{\theta}{4}}\,\di r\right)
 \lesssim\frac{\lambda^{\frac{\theta}{4}}}{(1+|\eta|)^\ell}
 \end{aligned}
\end{equation}
for $\eta\in\R^N$ and $0<\lambda\le2^{-1/\theta}$.
On $|\lambda z|>1$, put $v=\lambda z$. Since $\ell p-N=\theta/2$,
 we have
\begin{equation}\label{eq:density}
 \lambda^{-N}|g(\lambda^{-1}v)|
 \le\frac{\lambda^{\ell p-N}}{(\lambda+|v|)^{\ell p}}
 \lesssim\frac{\lambda^{\frac{\theta}{2}}}{(1+|v|)^\ell}
\end{equation}
for each $0<\lambda<1$ and a.a. $v\in\R^N$ with $|v|>1$.
By \eqref{eq:density} and \eqref{eq:conv} with $b=1-\lambda^\theta$, we obtain
\begin{equation}\label{eq:tail-kernel}
 \begin{aligned}
 \int_{|\lambda z|>1}G_\theta(\eta-\lambda z,1-\lambda^\theta)|g(z)|\,\di z
 &=\int_{|v|>1}G_\theta(\eta-v,1-\lambda^\theta)
                  \lambda^{-N}|g(\lambda^{-1}v)|\,\di v\\
 &\lesssim \lambda^{\frac{\theta}{2}}
   \int_{\R^N}\frac{G_\theta(\eta-v,1-\lambda^\theta)}{(1+|v|)^\ell}\,\di v
 \lesssim \frac{\lambda^{\frac{\theta}{2}}}{(1+|\eta|)^\ell}
 \end{aligned}
\end{equation}
for $\eta\in\R^N$ and $0<\lambda<1$.
Also, by \eqref{eq:kernel-upper} and $\ell p=N+\theta/2$, we obtain
\begin{equation}\label{eq:tail-mass}
 G_\theta(\eta,1)\int_{|\lambda z|>1}|g(z)|\,\di z
 \lesssim \frac{1}{(1+|\eta|)^\ell}\int_{\frac{1}{\lambda}}^\infty
                  r^{-1-\frac{\theta}{2}}\,\di r
 \lesssim \frac{\lambda^{\frac{\theta}{2}}}{(1+|\eta|)^\ell}
\end{equation}
for $\eta\in\R^N$ and $0<\lambda<1$.
Thus, by \eqref{eq:ell}, \eqref{eq:tail-kernel}, and \eqref{eq:tail-mass} we have
\[
 \left|\int_{\R^N}[G_\theta(\eta-\lambda z,1-\lambda^\theta)
                  -G_\theta(\eta,1)]g(z)\,\di z\right|
 \lesssim\frac{\lambda^{\frac{\theta}{4}}+\lambda^{\frac{\theta}{2}}}
           {(1+|\eta|)^\ell}
 \lesssim\frac{\lambda^{\frac{\theta}{4}}}{(1+|\eta|)^\ell}
\]
for $\eta\in\R^N$
and $0<\lambda\le2^{-1/\theta}$.

For each $2^{-1/\theta}<\lambda<1$ and a.a. $v\in\R^N$, we have
\[
 \lambda^{-N}|g(\lambda^{-1}v)|
 \lesssim (1+|\lambda^{-1}v|)^{-\ell p}
 \lesssim (1+|v|)^{-\ell}.
\]
Putting $v=\lambda z$ and applying \eqref{eq:conv} and \eqref{eq:kernel-upper},
we obtain
\[
 \begin{aligned}
 &\left|\int_{\R^N}[G_\theta(\eta-\lambda z,1-\lambda^\theta)
                -G_\theta(\eta,1)]g(z)\,\di z\right|\\
 &\lesssim \int_{\R^N}
     \frac{G_\theta(\eta-v,1-\lambda^\theta)}{(1+|v|)^\ell}\,\di v
    +G_\theta(\eta,1)\int_{\R^N}\frac{\di z}{(1+|z|)^{\ell p}}
\lesssim(1+|\eta|)^{-\ell}
 \lesssim\frac{\lambda^{\frac{\theta}{4}}}{(1+|\eta|)^\ell}
 \end{aligned}
\]
 for $\eta\in\R^N$ and $2^{-1/\theta}<\lambda<1$,
where we used $\ell p>N$ and $\lambda^{\theta/4}>2^{-1/4}$ for
$2^{-1/\theta}<\lambda<1$. This proves \eqref{eq:proj} for all $\eta\in\R^N$
and $0<\lambda<1$.
\end{proof}

For the proof of existence we recall the following lemma.

\begin{lemma}\label{lm:iteration}
Let $N\ge1$, $0<\theta\le 2$, $p>1$, $T>0$, and let $\mu$ be a nonnegative Radon measure on $\R^N$.
Suppose that problem~\eqref{eq:pde} possesses a supersolution $v$
in $\R^N\times(0,T)$.
Then problem~\eqref{eq:pde} possesses a minimal solution $u$
in $\R^N\times(0,T)$ satisfying
$0\le u(x,t)\le v(x,t)$
 for a.a. $(x,t)\in\R^N\times(0,T)$.
\end{lemma}
\begin{proof}
See \cite{HI18}*{Lemma~2.2}.
\end{proof}

\section{A necessary condition for the local-in-time solvability}\label{sec:nec}

In this section we prove the necessity of the condition
$\kappa\le\kappa_*$ in Theorem~\ref{th:main}.
To this end, it suffices to prove the following proposition.

\begin{proposition}\label{pr:necessary}
Let $\kappa\ge0$ and let $u$ be a solution of problem \eqref{eq:pde}
with \eqref{eq:data} in $\R^N\times(0,T)$. 
Then $\kappa\le\kappa_*$. Furthermore, if $\kappa=\kappa_*$, then
for $U$ as in \eqref{eq:vars} and every $r>0$ one has
\begin{equation}\label{eq:endpoint-lower}
 \lim_{L\to\infty}\operatorname*{ess\,inf}_{\substack{\tau\ge L\\|\eta|\le r}}
 \frac{\tau^{\frac{N}{\theta}}U(\eta,\tau)}{G_\theta(\eta,1)}
 = c_*,
 \qquad
 c_*:=\left(\frac{N}{\theta^2pI_\theta}\right)^{\frac{N}{\theta}} .
\end{equation}
\end{proposition}

\begin{proof}
Suppose that problem~\eqref{eq:pde} with \eqref{eq:data}
possesses a solution $u$ in $\R^N\times(0,T)$.
We first prove that there exists a finite $c\ge0$ such that
\begin{equation}\label{eq:scalar}
 \omega_{N-1}\kappa\le\frac{N}{\theta}c-\theta I_\theta c^p .
\end{equation}

To estimate $U^p$ from below in \eqref{eq:resc}, we compare $U$ with
$\tau^{-N/\theta}G_\theta(\eta,1)$ as in \eqref{eq:linear}.
By \eqref{eq:time-range}, $\tau>\log(1/r_0)$ for all $\tau>\tau_0$.
For $R>0$ and $L>\tau_0$, put
\begin{equation}\label{eq:liminf}
 b_R(L)=\operatorname*{ess\,inf}_{\substack{\tau\ge L\\|\eta|\le R}}
             \frac{\tau^{\frac{N}{\theta}}U(\eta,\tau)}{G_\theta(\eta,1)} .
\end{equation}
Since $U$ is finite almost everywhere in $\R^N\times(\tau_0,\infty)$
and $G_\theta(\eta,1)>0$ for all $\eta\in\R^N$, we have
$0\le b_R(L)<\infty$ for all $R>0$ and $L>\tau_0$.
By \eqref{eq:liminf}, for each $R>0$ and $L>\tau_0$ and a.a.
$(z,\sigma)$ with $|z|\le R$ and $\sigma\ge L$, we have
\begin{equation}\label{eq:br}
 U(z,\sigma)\ge b_R(L)\sigma^{-\frac{N}{\theta}}G_\theta(z,1) .
\end{equation}
Restricting the spatial integral in the second term of \eqref{eq:resc}
to $B(0,R)$ and using \eqref{eq:br}, we obtain, for each $R>0$ and
$L>\tau_0$ and a.a. $(\eta,\tau)\in\R^N\times[L,\infty)$,
\begin{align}
 U(\eta,\tau)
 &\ge \int_{\R^N}G_\theta(\eta-e^\tau z,1)\kappa\Phi(z)\,\di z\notag\\
 &+\theta b_R(L)^p\int_\tau^\infty\int_{|z|\le R}
 G_\theta(\eta-e^{\tau-\sigma}z,1-e^{\theta(\tau-\sigma)})
 [\sigma^{-\frac{N}{\theta}}G_\theta(z,1)]^p\,\di z\di\sigma .
 \label{eq:restricted}
\end{align}

We compare the two integrals in \eqref{eq:restricted} with
$\tau^{-N/\theta}G_\theta(\eta,1)$ as in \eqref{eq:liminf}.
For the first integral we have \eqref{eq:linear}.
In the second integral we first replace
$G_\theta(\eta-e^{\tau-\sigma}z,1-e^{\theta(\tau-\sigma)})$
by $G_\theta(\eta,1)$. Since $Np=N+\theta$, for $R>0$, $\eta\in\R^N$,
and $\tau>0$ we have
\begin{equation}\label{eq:time}
 \begin{aligned}
 \theta\int_\tau^\infty\!\int_{|z|\le R}G_\theta(\eta,1)
        [\sigma^{-\frac{N}{\theta}}G_\theta(z,1)]^p\,\di z\di\sigma
 &=\theta G_\theta(\eta,1)\int_{|z|\le R}G_\theta(z,1)^p\,\di z
             \int_\tau^\infty\sigma^{-\frac{N}{\theta}-1}\,\di\sigma\\
 &=\frac{\theta^2}{N}\tau^{-\frac{N}{\theta}}G_\theta(\eta,1)
             \int_{|z|\le R}G_\theta(z,1)^p\,\di z .
 \end{aligned}
\end{equation}
We next estimate the error arising from replacing
$G_\theta(\eta-e^{\tau-\sigma}z,1-e^{\theta(\tau-\sigma)})$
by $G_\theta(\eta,1)$ in the second term on the right-hand
side of \eqref{eq:restricted}.
To this end, we apply Lemma~\ref{lm:sem}
with $\lambda=e^{\tau-\sigma}$. By \eqref{eq:kernel-upper}
and \eqref{eq:weight} we can choose $C>0$ independently of $R$ so that
\[
 0\le g(z):=C^{-1}G_\theta(z,1)^p\chi_{B(0,R)}(z)
 \le (1+|z|)^{-\ell p}\qquad(z\in\R^N,\ R>0).
\]
By \eqref{eq:proj} with this $g$ and $\lambda=e^{\tau-\sigma}$,
for $R>0$, $\eta\in\R^N$, and $0<\tau<\sigma$ we obtain
\begin{equation}\label{eq:spatial}
 \begin{aligned}
 &\left|\int_{|z|\le R}
 [G_\theta(\eta-e^{\tau-\sigma}z,1-e^{\theta(\tau-\sigma)})
       -G_\theta(\eta,1)]G_\theta(z,1)^p\,\di z\right|
       \lesssim\frac{ e^{-\frac{\theta}{4}(\sigma-\tau)}}{(1+|\eta|)^\ell}.
 \end{aligned}
\end{equation}
Multiplying \eqref{eq:spatial} by $\theta\sigma^{-Np/\theta}$ and
integrating over $(\tau,\infty)$, we obtain by \eqref{eq:time},
for $R>0$, $\eta\in\R^N$, and $\tau>0$,
\begin{equation}\label{eq:profile}
 \begin{aligned}
 &\left|\theta\int_\tau^\infty\int_{|z|\le R}
 G_\theta(\eta-e^{\tau-\sigma}z,1-e^{\theta(\tau-\sigma)})
       [\sigma^{-\frac{N}{\theta}}G_\theta(z,1)]^p\,\di z\,\di\sigma
       -\frac{\theta^2}{N}\tau^{-\frac{N}{\theta}}
       G_\theta(\eta,1)\int_{|z|\le R}G_\theta(z,1)^p\,\di z\right|\\
 &\lesssim\frac{1}{(1+|\eta|)^\ell}
     \int_\tau^\infty e^{-\frac{\theta}{4}(\sigma-\tau)}
\sigma^{-\frac{N}{\theta}-1}\,\di\sigma
\lesssim \frac{\tau^{-\frac{N}{\theta}-1}}{(1+|\eta|)^\ell}
          \int_0^\infty e^{-\frac{\theta}{4}r}\,\di r
 \lesssim \frac{\tau^{-\frac{N}{\theta}-1}}{(1+|\eta|)^\ell}.
 \end{aligned}
\end{equation}
Here, we put $r=\sigma-\tau$. The implicit constant in \eqref{eq:profile}
is independent of $R$.

We now use the lower bounds in \eqref{eq:linear} and \eqref{eq:profile}
for the two integrals in \eqref{eq:restricted}. For each $R>0$ and
$L>\tau_0$, and a.a. $(\eta,\tau)\in\R^N\times[L,\infty)$ we obtain
\begin{equation}\label{eq:lower}
 \begin{aligned}
 U(\eta,\tau)
 &\ge\frac{\theta\omega_{N-1}\kappa}{N}\tau^{-\frac{N}{\theta}}G_\theta(\eta,1)
       -\frac{C\kappa\tau^{-\frac{N}{\theta}-1}}{(1+|\eta|)^\ell}\\
 &+b_R(L)^p\left[\frac{\theta^2}{N}\tau^{-\frac{N}{\theta}}G_\theta(\eta,1)
      \int_{|z|\le R}G_\theta(z,1)^p\,\di z
      -\frac{C\tau^{-\frac{N}{\theta}-1}}{(1+|\eta|)^\ell}\right]\\
 &\ge \frac{\theta}{N}\tau^{-\frac{N}{\theta}}G_\theta(\eta,1)
 \left[\omega_{N-1}\kappa+
       \theta b_R(L)^p\int_{|z|\le R}G_\theta(z,1)^p\,\di z\right]
-\frac{C(\kappa+b_R(L)^p)\tau^{-\frac{N}{\theta}-1}}{(1+|\eta|)^\ell}.
 \end{aligned}
\end{equation}
For $R>0$, $|\eta|\le R$, and $\tau\ge L>\tau_0$, we have
\[
 \frac{1}{\tau(1+|\eta|)^\ell G_\theta(\eta,1)}
 \le\frac{1}{L\min_{|y|\le R}G_\theta(y,1)} .
\]
Multiplying \eqref{eq:lower} by $N\tau^{N/\theta}/[\theta G_\theta(\eta,1)]$,
we obtain
\begin{equation}\label{eq:normalized-lower}
 \begin{aligned}
 \frac{N}{\theta}\frac{\tau^{\frac{N}{\theta}}U(\eta,\tau)}{G_\theta(\eta,1)}
 &\ge\omega_{N-1}\kappa+\theta b_R(L)^p
          \int_{|z|\le R}G_\theta(z,1)^p\,\di z
      -\frac{C_R}{L}(\kappa+b_R(L)^p)
 \end{aligned}
\end{equation}
 for all $R>0$ and $L>\tau_0$ and a.a. $(\eta,\tau)$
with $|\eta|\le R$ and $\tau\ge L$,
where $C_R=CN/[\theta\min_{|y|\le R}G_\theta(y,1)]<\infty$.
Taking the essential infimum in \eqref{eq:normalized-lower} over
$|\eta|\le R$ and $\tau\ge L$, we obtain by \eqref{eq:liminf}
\begin{equation}\label{eq:lowerL}
 \frac{N}{\theta}b_R(L)
 \ge \left(\omega_{N-1}-\frac{C_R}{L}\right)\kappa
 +\left(\theta\int_{|z|\le R}G_\theta(z,1)^p\,\di z
          -\frac{C_R}{L}\right)b_R(L)^p 
\end{equation}
for all $R>0$ and $L>\tau_0$.

To bound $b_R(L)$ as $L\to\infty$, for each $R>0$ we choose
$L_R>\tau_0$ so large that
\begin{equation}\label{eq:large-L}
 \frac{C_R}{L}\le
 \min\left\{\omega_{N-1},\frac{\theta}{2}
                 \int_{|z|\le R}G_\theta(z,1)^p\,\di z\right\}
\end{equation}
for all $L\ge L_R$.
By \eqref{eq:lowerL} and \eqref{eq:large-L}
we have
\[
 \frac{\theta}{2}b_R(L)^p\int_{|z|\le R}G_\theta(z,1)^p\,\di z
 \le\frac{N}{\theta}b_R(L)
\]
for $R>0$ and $L\ge L_R$.
If $b_R(L)>0$, we divide by $b_R(L)$. If $b_R(L)=0$, the following
bound is immediate. In either case, 
\begin{equation}\label{eq:bounded-b}
 b_R(L)^{p-1}\le
 \frac{2N}{\displaystyle\theta^2\int_{|z|\le R}G_\theta(z,1)^p\,\di z}
\end{equation}
for $R>0$ and $L\ge L_R$.
By \eqref{eq:liminf} we have
$b_R(L_1)\le b_R(L_2)$  for all $R>0$ and $\tau_0<L_1\le L_2$.  Thus, by \eqref{eq:bounded-b},
\[
 b_R:=\lim_{L\to\infty}b_R(L)<\infty,\qquad
 \lim_{L\to\infty}\frac{C_R}{L}(\kappa+b_R(L)^p)=0 
\]
for every $R>0$.
Letting $L\to\infty$ in \eqref{eq:lowerL}, we obtain 
\begin{equation}\label{eq:targetR}
 \omega_{N-1}\kappa
 \le\frac{N}{\theta}b_R-\theta b_R^p\int_{|z|\le R}G_\theta(z,1)^p\,\di z 
\end{equation}
for all $R>0$.
By \eqref{eq:liminf} we have
\[
 0\le b_{R_2}(L)\le b_{R_1}(L),\qquad
 0\le b_{R_2}\le b_{R_1}\quad(0<R_1\le R_2),
\]
for $0<R_1\le R_2$ and $L>\tau_0$.
Set $c=\lim_{R\to\infty}b_R\in[0,b_1]$.
By \eqref{eq:targetR} and the monotone convergence theorem, we obtain
\[
 \omega_{N-1}\kappa
 \le\lim_{R\to\infty}\left[\frac{N}{\theta}b_R
    -\theta b_R^p\int_{|z|\le R}G_\theta(z,1)^p\,\di z\right]
 =\frac{N}{\theta}c-\theta c^p\int_{\R^N}G_\theta(z,1)^p\,\di z .
\]
This proves \eqref{eq:scalar}.

We now maximize the right-hand side of \eqref{eq:scalar}.
Since $p-1=\theta/N$, we have
\[
 \frac{\di}{\di s}\left(\frac{N}{\theta}s-\theta I_\theta s^p\right)
 =\frac{N}{\theta}-\theta p I_\theta s^{\frac{\theta}{N}}  \quad (s>0).
\]
Thus, the maximum over $s\ge0$ is attained only at the value $c_*$
in \eqref{eq:endpoint-lower}, for which
\begin{equation}\label{eq:root}
 \theta p I_\theta c_*^{p-1}
 =\theta p I_\theta\frac{N}{\theta^2p I_\theta}=\frac{N}{\theta}.
\end{equation}
For the value $c\ge0$ obtained in \eqref{eq:scalar}, by \eqref{eq:root}
and \eqref{eq:astar} we have
\[
 \begin{aligned}
 \omega_{N-1}\kappa
 &\le\frac{N}{\theta}c-\theta I_\theta c^p
 \le\frac{N}{\theta}c_*-\theta I_\theta c_*^p
 =\frac{N}{\theta}\left(1-\frac{1}{p}\right)c_*
 =\frac{N}{N+\theta}c_*=\omega_{N-1}\kappa_* .
 \end{aligned}
\]
Consequently, $\kappa\le\kappa_*$. If $\kappa=\kappa_*$, then equality
holds throughout. By the uniqueness of the maximizer, $c=c_*$.
It remains to prove \eqref{eq:endpoint-lower}.
Let $0<r<R$. Since $b_r(L)\ge b_R(L)$, by \eqref{eq:br}
we have
\[
 \begin{aligned}
 U(z,\sigma)^p
 &\ge \sigma^{-\frac{N}{\theta}-1}G_\theta(z,1)^p
 \left[
 b_R(L)^p\chi_{B(0,R)}(z)
 +(b_r(L)^p-b_R(L)^p)\chi_{B(0,r)}(z)
 \right]
 \end{aligned}
\]
for every $L>\tau_0$ and a.a.
$(z,\sigma)\in\R^N\times[L,\infty)$.
Substituting this inequality into \eqref{eq:resc}
and applying \eqref{eq:profile} with $R$ and $r$,
we obtain, as in \eqref{eq:lowerL},
\[
 \begin{aligned}
 \frac{N}{\theta}b_R(L)
 &\ge \omega_{N-1}\kappa_*
 +\theta b_R(L)^p
       \int_{|z|\le R}G_\theta(z,1)^p\,\di z
 +\theta(b_r(L)^p-b_R(L)^p)
       \int_{|z|\le r}G_\theta(z,1)^p\,\di z\\
 &\quad
 -\frac{C_R}{L}(\kappa_*+b_r(L)^p)
 \end{aligned}
\]
for $0<r<R$ and $L>\tau_0$.
Letting $L\to\infty$ and using \eqref{eq:bounded-b},
we obtain
\[
 \begin{aligned}
 \frac{N}{\theta}b_R
 &\ge \omega_{N-1}\kappa_*
 +\theta b_R^p\int_{|z|\le R}G_\theta(z,1)^p\,\di z
 +\theta(b_r^p-b_R^p)
       \int_{|z|\le r}G_\theta(z,1)^p\,\di z
 \end{aligned}
\]
for $0<r<R$.
Since $b_R\to c_*$ as $R\to\infty$, we have
\[
 \begin{aligned}
 0
 &=\frac{N}{\theta}c_*-\omega_{N-1}\kappa_*
       -\theta I_\theta c_*^p
    \ge\theta(b_r^p-c_*^p)
       \int_{|z|\le r}G_\theta(z,1)^p\,\di z
 \ge0
 \end{aligned}
\]
for every $r>0$.
Hence $b_r=c_*$ for every $r>0$.
This proves \eqref{eq:endpoint-lower}.
\end{proof}

\section{A supersolution at the critical coefficient}\label{sec:exist}

In this section we construct a supersolution of problem \eqref{eq:pde}
for $\kappa=\kappa_*$. Since $\kappa\Phi(x)\le \kappa_*\Phi(x)$ for all
$x\in\R^N\setminus\{0\}$ and $0\le\kappa\le\kappa_*$, we can use this supersolution
for all $0\le\kappa\le\kappa_*$ in Section~\ref{sec:main-proof}.

\subsection{Choice of the supersolution}

In this subsection we consider what form a supersolution of
problem~\eqref{eq:pde} should take when $\kappa=\kappa_*$.
In Subsection~\ref{subsec:verification} we prove that the function
thus obtained is indeed a supersolution for sufficiently small $T>0$.
For a nonnegative measurable function $V$ on $\R^N\times(0,\infty)$,
put, for $\eta\in\R^N$ and $\tau>0$,
\begin{equation}\label{eq:F}
 \begin{aligned}
 \cF[V](\eta,\tau)
 &:=\int_{\R^N}G_\theta(\eta-e^\tau z,1)\kappa_*\Phi(z)\,\di z\\
 &+\theta\int_\tau^\infty\int_{\R^N}
 G_\theta(\eta-e^{\tau-\sigma}z,1-e^{\theta(\tau-\sigma)})
       V(z,\sigma)^p\,\di z \di\sigma .
 \end{aligned}
\end{equation}
In view of \eqref{eq:resc}, we seek a nonnegative function $\overline U$
such that, for sufficiently small $T>0$,
\begin{equation}\label{eq:goal}
 \overline U(\eta,\tau)\ge\cF[\overline U](\eta,\tau)
\end{equation}
for all $\eta\in\R^N$ and $\tau>\tau_0$, where $\tau_0$ is given by
\eqref{eq:time-range}.

In view of \eqref{eq:endpoint-lower} in
Proposition~\ref{pr:necessary}, we take
\[
 W(\eta,\tau):=c_*\tau^{-\frac{N}{\theta}}G_\theta(\eta,1)
 \qquad(\eta\in\R^N,\ \tau>0)
\]
as the leading term of $\overline U$,
where $c_*$ is as in \eqref{eq:endpoint-lower}.
Substituting $W$ in \eqref{eq:F}, we obtain
\begin{equation}\label{eq:substitute-W}
 \begin{aligned}
 \cF[W](\eta,\tau)-W(\eta,\tau)
 &=\int_{\R^N}G_\theta(\eta-e^\tau z,1)\kappa_*\Phi(z)\,\di z
          -c_*\tau^{-\frac{N}{\theta}}G_\theta(\eta,1)\\
 &+\theta c_*^p\int_\tau^\infty\int_{\R^N}
 G_\theta(\eta-e^{\tau-\sigma}z,1-e^{\theta(\tau-\sigma)})
 [\sigma^{-\frac{N}{\theta}}G_\theta(z,1)]^p\,\di z\di\sigma 
 \end{aligned}
\end{equation}
for $\eta\in\R^N$ and $\tau>0$.
For the last term in \eqref{eq:substitute-W}, we multiply \eqref{eq:profile}
by $c_*^p$ and let $R\to\infty$. By \eqref{eq:astar},
\[
 \int_{|z|\le R}G_\theta(z,1)^p\,\di z\to I_\theta<\infty
 \qquad(R\to\infty).
\]
Since the error bound in \eqref{eq:profile} is independent of $R$,
we obtain by the monotone convergence theorem in the two nonnegative integrals
\begin{equation}\label{eq:whole-profile}
 \begin{aligned}
 &\left|\theta c_*^p\int_\tau^\infty\!\int_{\R^N}
 G_\theta(\eta-e^{\tau-\sigma}z,1-e^{\theta(\tau-\sigma)})
 [\sigma^{-\frac{N}{\theta}}G_\theta(z,1)]^p\,\di z\di\sigma-\frac{\theta^2}{N}I_\theta c_*^p
          \tau^{-\frac{N}{\theta}}G_\theta(\eta,1)\right|\\
 &\lesssim\frac{ c_*^p\tau^{-\frac{N}{\theta}-1}}{(1+|\eta|)^\ell}
 \end{aligned}
\end{equation}
for $\eta\in\R^N$ and $\tau>0$.
By \eqref{eq:astar}, \eqref{eq:endpoint-lower}, and \eqref{eq:root} we have
\begin{equation}\label{eq:balance}
 \frac{\theta\omega_{N-1}\kappa_*}{N}+\frac{\theta^2}{N}I_\theta c_*^p
 =\frac{\theta}{N+\theta}c_*+\frac{c_*}{p}=c_* .
\end{equation}
Applying \eqref{eq:linear} and \eqref{eq:whole-profile} to the two
integrals in \eqref{eq:substitute-W}, respectively, we obtain
\begin{equation}\label{eq:trial}
 \cF[W]-W
 =\underbrace{\left(\frac{\theta\omega_{N-1}\kappa_*}{N}
       +\frac{\theta^2}{N}I_\theta c_*^p-c_*\right)}_
       {=\,0\ \text{by }\eqref{eq:balance}}
       \tau^{-\frac{N}{\theta}}G_\theta(\eta,1)
 +O\left(\frac{\tau^{-\frac{N}{\theta}-1}}{(1+|\eta|)^\ell}\right)
\end{equation}
as $\tau\to\infty$, uniformly in $\eta\in\R^N$.

Fix $r>0$. Since $\min_{|\eta|\le r}G_\theta(\eta,1)>0$,
we obtain from \eqref{eq:trial}, uniformly for $|\eta|\le r$,
\[
 \frac{\cF[W](\eta,\tau)}{W(\eta,\tau)}
 =1+O\left(\frac{1}{\tau(1+|\eta|)^\ell G_\theta(\eta,1)}\right)
 =1+O\left(\frac{1}{\tau}\right)
 \qquad(\tau\to\infty).
\]
By
\eqref{eq:linear}, \eqref{eq:whole-profile}, and \eqref{eq:trial} we have
\begin{equation}\label{eq:residual}
 \cF[W](\eta,\tau)-W(\eta,\tau)
 \le \frac{C_0\tau^{-\frac{N}{\theta}-1}}{(1+|\eta|)^\ell}
\end{equation}
for all $\eta\in\R^N$ and $\tau\ge\log(1/r_0)$, where $C_0>0$.

To see why we need a correction to $W$, we consider $x$ away from the origin.
Since the nonlinear integral in \eqref{eq:F} is nonnegative, by
\eqref{eq:self}, \eqref{eq:scale}, and \eqref{eq:kernel-upper},
putting $z=x-t^{1/\theta}w$, we have
\begin{equation}\label{eq:away}
 \begin{aligned}
 t^{-\frac{N}{\theta}}(\cF[W]-W)(t^{-\frac{1}{\theta}}x,\tau)
 &\ge [\G(t)\kappa_*\Phi](x)-c_*\tau^{-\frac{N}{\theta}}G_\theta(x,t)\\
 &\ge\int_{\R^N}G_\theta(w,1)
          \kappa_*\Phi(x-t^{\frac{1}{\theta}}w)\,\di w
       -\frac{Cc_*t\tau^{-\frac{N}{\theta}}}{|x|^{N+\theta}} 
 \end{aligned}
\end{equation}
for $0<|x|<r_0$ and
$0<t=e^{-\theta\tau}<T$.
For all $x$ with $0<|x|<r_0$, we have
$\kappa_*\Phi(x-t^{1/\theta}w)\to \kappa_*\Phi(x)$ as $t\to0^+$
for every $w\in\R^N$. Applying Fatou's lemma to \eqref{eq:away}, we obtain
\begin{equation}\label{eq:at-x}
 \liminf_{t\to0^+}
 t^{-\frac{N}{\theta}}(\cF[W]-W)(t^{-\frac{1}{\theta}}x,\tau)
 \ge \kappa_*\Phi(x)\int_{\R^N}G_\theta(w,1)\,\di w\overset{\eqref{eq:kernel-mass}}{=}\kappa_*\Phi(x)>0 
\end{equation}
for $0<|x|<r_0$ and $\tau=\theta^{-1}\log(1/t)$.
For $0<|x|<r_0$ and $t=e^{-\theta\tau}\in(0,T)$,
$0<G_\theta(x,t)\lesssim t|x|^{-N-\theta}\to0$ as $t\to0^+$
by \eqref{eq:kernel-upper}. Thus, by \eqref{eq:self} and \eqref{eq:at-x} we obtain
\begin{equation}\label{eq:away-ratio}
 \frac{(\cF[W]-W)(e^\tau x,\tau)}{G_\theta(e^\tau x,1)}
 =\frac{t^{-\frac{N}{\theta}}(\cF[W]-W)(t^{-\frac{1}{\theta}}x,\tau)}
        {G_\theta(x,t)}
 \to\infty\qquad(t\to0^+)
\end{equation}
for $0<|x|<r_0$.
In particular, $W$ fails to satisfy \eqref{eq:goal}.
Suppose that $0\le R(\eta,\tau)\le M G_\theta(\eta,1)$ for all
$\eta\in\R^N$ and $\tau>0$, where $M>0$. By \eqref{eq:F} and
\eqref{eq:away-ratio}, 
\[
 \frac{(\cF[W+R]-W-R)(e^\tau x,\tau)}{G_\theta(e^\tau x,1)}
 \ge \frac{(\cF[W]-W)(e^\tau x,\tau)}{G_\theta(e^\tau x,1)}-M
 \to\infty\qquad(\tau\to\infty)
\]
for every $0<|x|<r_0$ and $\tau>0$.
Thus, we cannot use a bounded nonnegative multiple of $G_\theta(\eta,1)$
as the only correction to $W$.

We now seek a nonnegative measurable function $R$ on
$\R^N\times(0,\infty)$ such that $\overline U:=W+R$
satisfies \eqref{eq:goal}, that is,
\[
 \cF[W+R](\eta,\tau)-(W+R)(\eta,\tau)\le0
 \qquad(\eta\in\R^N,\ \tau>\tau_0),
\]
for sufficiently small $T>0$.
For $z\in\R^N$ and $0<\tau<\sigma$, put
\[
 D_R(z,\sigma)=(W(z,\sigma)+R(z,\sigma))^p-W(z,\sigma)^p,\qquad
 \lambda=e^{\tau-\sigma}.
\]
For $\eta\in\R^N$ and $\tau>0$, suppose for the moment that the integrals
below converge absolutely. 
Substituting $(W+R)^p=W^p+D_R$ in \eqref{eq:F}
and adding and subtracting $G_\theta(\eta,1)$ in the integral containing
$D_R$, we obtain
\begin{equation}\label{eq:split-R}
 \begin{aligned}
 \cF[W+R]-(W+R)
 &=\cF[W]-W-R+\theta\int_\tau^\infty\!\int_{\R^N}
   G_\theta(\eta-\lambda z,1-\lambda^\theta)D_R(z,\sigma)\,\di z\di\sigma\\
 &=\cF[W]-W-R
 +\theta G_\theta(\eta,1)\int_\tau^\infty\!\int_{\R^N}
        D_R(z,\sigma)\,\di z\di\sigma\\
 &+\theta\int_\tau^\infty\int_{\R^N}
    [G_\theta(\eta-\lambda z,1-\lambda^\theta)-G_\theta(\eta,1)]
        D_R(z,\sigma)\,\di z\di\sigma .
 \end{aligned}
\end{equation}
We shall bound the last integral in \eqref{eq:split-R} by a constant
multiple of the right-hand side of \eqref{eq:residual}. We then choose
$R$ to account for this bound and the integral multiplied by
$\theta G_\theta(\eta,1)$ in \eqref{eq:split-R}.

To retain $W$ as
the leading term on each bounded set of $\eta$, we impose
\begin{equation}\label{eq:R-small}
 \lim_{\tau\to\infty}\sup_{\eta\in\R^N}
 \tau^{\frac{N}{\theta}}(1+|\eta|)^\ell R(\eta,\tau)=0 .
\end{equation}
By \eqref{eq:R-small}, we may choose $\tau_R\ge\log(1/r_0)$ such that
\begin{equation}\label{eq:R-bound}
 \sup_{z\in\R^N}\sigma^{\frac{N}{\theta}}(1+|z|)^\ell R(z,\sigma)\le1
 \qquad(\sigma\ge\tau_R).
\end{equation}
By \eqref{eq:R-bound}, \eqref{eq:kernel-upper}, and \eqref{eq:weight},
we have
\[
 0\le R(z,\sigma)\le\frac{\sigma^{-\frac{N}{\theta}}}{(1+|z|)^\ell},
 \qquad
 W(z,\sigma)+R(z,\sigma)
 \lesssim\frac{\sigma^{-\frac{N}{\theta}}}{(1+|z|)^\ell}
\]
for $z\in\R^N$ and $\sigma\ge\tau_R$.
Since $Np=N+\theta$,  we obtain
\begin{equation}\label{eq:power}
 0\le D_R(z,\sigma)\le (W(z,\sigma)+R(z,\sigma))^p
 \lesssim\frac{\sigma^{-\frac{N}{\theta}-1}}{(1+|z|)^{\ell p}} 
\end{equation}
for all $z\in\R^N$ and $\sigma\ge\tau_R$.
By \eqref{eq:power} and \eqref{eq:weight} we have
\begin{equation}\label{eq:dominate}
 \begin{aligned}
 0\le\int_\tau^\infty\!\int_{\R^N}D_R(z,\sigma)\,\di z\di\sigma
 &\lesssim \int_\tau^\infty\sigma^{-\frac{N}{\theta}-1}\,\di\sigma
         \int_{\R^N}\frac{\di z}{(1+|z|)^{\ell p}}
=\frac{\theta}{N}\tau^{-\frac{N}{\theta}}
         \int_{\R^N}\frac{\di z}{(1+|z|)^{\ell p}}<\infty
 \end{aligned}
\end{equation}
for $\tau\ge\tau_R$.
To estimate the integral of the absolute value in the last term of
\eqref{eq:split-R}, we use Lemma~\ref{lm:sem} with the following choice
of $g$. For $\eta\in\R^N$ and $\sigma>\tau\ge\tau_R$, set
$\lambda=e^{\tau-\sigma}$ and
\[
 g(z)=\frac{\operatorname{sgn}\left[
       G_\theta(\eta-\lambda z,1-\lambda^\theta)-G_\theta(\eta,1)\right]}
            {(1+|z|)^{\ell p}}
 \qquad(z\in\R^N).
\]
Then $|g(z)|\le(1+|z|)^{-\ell p}$ for all $z\in\R^N$. 
By \eqref{eq:proj} we obtain
\[
 \begin{aligned}
 &\int_{\R^N}\frac{|G_\theta(\eta-\lambda z,1-\lambda^\theta)-G_\theta(\eta,1)|}
                      {(1+|z|)^{\ell p}}\,\di z\\
 &=\int_{\R^N}[G_\theta(\eta-\lambda z,1-\lambda^\theta)-G_\theta(\eta,1)]
                 g(z)\,\di z
 \lesssim\frac{ e^{-\frac{\theta}{4}(\sigma-\tau)}}{(1+|\eta|)^\ell}
 \end{aligned}
\]
for $\eta\in\R^N$ and $\sigma>\tau\ge\tau_R$.
Thus, by \eqref{eq:power}, estimating the integral in $\sigma$ as in
\eqref{eq:profile}, we obtain
\begin{equation}\label{eq:perr}
 \begin{aligned}
 &\left|\theta\int_\tau^\infty\!\int_{\R^N}
 [G_\theta(\eta-\lambda z,1-\lambda^\theta)-G_\theta(\eta,1)]
 D_R(z,\sigma)\,\di z\di\sigma\right|\\
 &\le\theta\int_\tau^\infty\int_{\R^N}
 |G_\theta(\eta-\lambda z,1-\lambda^\theta)-G_\theta(\eta,1)|
 D_R(z,\sigma)\,\di z\di\sigma\\
 &\le\frac{C}{(1+|\eta|)^\ell}\int_\tau^\infty
 e^{-\frac{\theta}{4}(\sigma-\tau)}\sigma^{-\frac{N}{\theta}-1}\,\di\sigma
 \le\frac{C'\tau^{-\frac{N}{\theta}-1}}{(1+|\eta|)^\ell}
 \end{aligned}
\end{equation}
 for $\eta\in\R^N$ and $\tau\ge\tau_R$.
Since $G_\theta(\eta-\lambda z,1-\lambda^\theta)\le G_\theta(\eta,1)
+|G_\theta(\eta-\lambda z,1-\lambda^\theta)-G_\theta(\eta,1)|$
for $\eta,z\in\R^N$ and $0<\lambda<1$, we obtain from
\eqref{eq:dominate} and \eqref{eq:perr} that all the integrals containing
$D_R$ in \eqref{eq:split-R} converge absolutely for $\eta\in\R^N$ and
$\tau\ge\tau_R$. Thus, by \eqref{eq:linear} and \eqref{eq:whole-profile},
we may use \eqref{eq:split-R} for all $\eta\in\R^N$ and $\tau\ge\tau_R$.
Substituting \eqref{eq:residual} and \eqref{eq:perr} in
\eqref{eq:split-R}, we obtain
\begin{equation}\label{eq:upper}
 \begin{aligned}
 &\cF[W+R]-(W+R)
 \le
 \underbrace{\frac{C_1\tau^{-\frac{N}{\theta}-1}}{(1+|\eta|)^\ell}}_
       {\text{from }\eqref{eq:residual}\text{ and }\eqref{eq:perr}}
 +\underbrace{\theta G_\theta(\eta,1)\int_\tau^\infty\!\int_{\R^N}
             D_R(z,\sigma)\,\di z\,\di\sigma}_
       {\text{increase due to }R}
 -R(\eta,\tau)
 \end{aligned}
\end{equation}
for $\eta\in\R^N$ and $\tau\ge\tau_R$.
Here, $C_1=C_0+C'$ is independent of $R$, whereas $\tau_R$ may depend on $R$.

To absorb the first term on the right-hand side of \eqref{eq:upper},
we fix $E>C_1$ and put
\begin{equation}\label{eq:space-correction}
 R=R_0+R_1,\qquad
 R_0(\eta,\tau)=\frac{E\tau^{-\frac{N}{\theta}-1}}{(1+|\eta|)^\ell},
 \qquad R_1(\eta,\tau)\ge0, \qquad (\eta\in\R^N, \,\, \tau>0).
\end{equation}
We require $R=R_0+R_1$ to satisfy \eqref{eq:R-small}.
Substituting \eqref{eq:space-correction} in \eqref{eq:upper}, we obtain
\begin{equation}\label{eq:after-space}
 \begin{aligned}
 &\cF[W+R]-(W+R)
 \le
 \underbrace{-\frac{(E-C_1)\tau^{-\frac{N}{\theta}-1}}{(1+|\eta|)^\ell}
             \vphantom{\int_\tau^\infty}}_{<\,0}
 +\underbrace{\theta G_\theta(\eta,1)\int_\tau^\infty\!\int_{\R^N}
          D_R(z,\sigma)\,\di z\di\sigma-R_1(\eta,\tau)}_
          {\text{to be made nonpositive}} 
 \end{aligned}
\end{equation}
for $E>C_1$, $\eta\in\R^N$, and $\tau\ge\tau_R$.
Writing $D_R=D_{R_1}+(D_R-D_{R_1})$ in \eqref{eq:after-space},
we obtain the following sufficient condition for \eqref{eq:goal}
at each $(\eta,\tau)$ with $\eta\in\R^N$ and $\tau\ge\tau_R$, provided $E>C_1$.
\begin{equation}\label{eq:R1-target}
 \begin{aligned}
 &R_1(\eta,\tau)-\theta G_\theta(\eta,1)
     \int_\tau^\infty\!\int_{\R^N}D_{R_1}(z,\sigma)\,\di z\di\sigma
     \ge\theta G_\theta(\eta,1)\int_\tau^\infty\!\int_{\R^N}
      (D_R-D_{R_1})(z,\sigma)\,\di z\di\sigma .
 \end{aligned}
\end{equation}
To estimate the right-hand side of \eqref{eq:R1-target}, we write
\begin{equation}\label{eq:power-difference}
 \begin{aligned}
 D_R-D_{R_1}
 &=(W+R_1+R_0)^p-(W+R_1)^p
 =pR_0\int_0^1(W+R_1+qR_0)^{p-1}\,\di q 
 \end{aligned}
\end{equation}
for $E>C_1$, $z\in\R^N$, and $\sigma>0$.
For $E>C_1$, $z\in\R^N$, $\sigma>0$, and $0\le q\le1$ we have
$W\le W+R_1+qR_0\le W+R$. Thus, by \eqref{eq:power-difference} and
\eqref{eq:space-correction}, 
\[
 pW^{p-1}R_0\le D_R-D_{R_1}\le p(W+R)^{p-1}R_0,\qquad
 \sigma^{-\frac{N(p-1)}{\theta}}\sigma^{-\frac{N}{\theta}-1}
   =\sigma^{-\frac{N}{\theta}-2}.
\]
for $E>C_1$, $z\in\R^N$, and $\sigma>0$.
Substituting $W=c_*\sigma^{-N/\theta}G_\theta(z,1)$ in the lower
bound and applying \eqref{eq:power} to the upper bound, we obtain
\begin{equation}\label{eq:increment}
 \frac{p c_*^{p-1} E\sigma^{-\frac{N}{\theta}-2}G_\theta(z,1)^{p-1}}
      {(1+|z|)^\ell}
 \le (D_R-D_{R_1})(z,\sigma)
 \lesssim \frac{E\sigma^{-\frac{N}{\theta}-2}}{(1+|z|)^{\ell p}} 
\end{equation}
for $E>C_1$, $z\in\R^N$, and $\sigma\ge\tau_R$.
By \eqref{eq:kernel-upper} and \eqref{eq:weight} we have
\begin{equation}\label{eq:mass-integrals}
 0<\int_{\R^N}\frac{G_\theta(z,1)^{p-1}}{(1+|z|)^\ell}\,\di z
 \lesssim \int_{\R^N}\frac{\di z}{(1+|z|)^{\ell p}}<\infty,\qquad
 \int_\tau^\infty\sigma^{-\frac{N}{\theta}-2}\,\di\sigma
 =\frac{\theta}{N+\theta}\tau^{-\frac{N}{\theta}-1},
\end{equation}
for $0<\theta\le2$
and $\tau>0$.
Integrating \eqref{eq:increment} over $\R^N\times(\tau,\infty)$ and
using \eqref{eq:mass-integrals}, we obtain
\begin{equation}\label{eq:pmass}
 C_2^{-1}E\tau^{-\frac{N}{\theta}-1}
 \le\theta\int_\tau^\infty\!\int_{\R^N}
       (D_R-D_{R_1})(z,\sigma)\,\di z\di\sigma
 \le C_2E\tau^{-\frac{N}{\theta}-1}
\end{equation}
for $E>C_1$ and $\tau\ge\tau_R$,
where $C_2>0$ is independent of $E$ and $R_1$.
If $R_1\equiv0$, then $D_{R_1}=0$ and the left-hand side of
\eqref{eq:R1-target} vanishes for all $\eta\in\R^N$ and $\tau>0$.
Since $\sigma^{N/\theta}(1+|z|)^\ell R_0(z,\sigma)=E/\sigma$ for
$z\in\R^N$ and $\sigma>0$, we may take
$\tau_{R_0}=\max\{\log(1/r_0),E\}$. By \eqref{eq:after-space} and
\eqref{eq:pmass} we have
\begin{equation}\label{eq:R0-alone}
 \cF[W+R_0]-(W+R_0)
 \le\underbrace{-\frac{(E-C_1)\tau^{-\frac{N}{\theta}-1}}{(1+|\eta|)^\ell}}_
        {\text{from }\eqref{eq:space-correction}}
 +\underbrace{C_2E\tau^{-\frac{N}{\theta}-1}G_\theta(\eta,1)
       \vphantom{\frac{(E-C_1)\tau^{-\frac{N}{\theta}-1}}{(1+|\eta|)^\ell}}}_
        {\text{from }\eqref{eq:pmass}} 
\end{equation}
for $E>C_1$, $\eta\in\R^N$ and $\tau\ge\tau_{R_0}$.
At $\eta=0$,  the right-hand side
of \eqref{eq:R0-alone} equals
\[
 E\tau^{-\frac{N}{\theta}-1}
 \left[C_2G_\theta(0,1)-1+\frac{C_1}{E}\right].
\]
for $E>C_1$ and $\tau\ge\tau_{R_0}$.
Without the bound $C_2G_\theta(0,1)<1$ we cannot deduce \eqref{eq:goal}
from \eqref{eq:R0-alone} by increasing $E$.

To choose $R_1$, we add the integral containing $D_{R_1}$ to both sides
of \eqref{eq:R1-target} and multiply by $\tau^{N/\theta}/G_\theta(\eta,1)$.
Since $D_{R_1}\ge0$ for $z\in\R^N$ and $\sigma>0$, by \eqref{eq:pmass}
we obtain
\begin{equation}\label{eq:R1-order}
 \begin{aligned}
 \frac{\tau^{\frac{N}{\theta}}R_1(\eta,\tau)}{G_\theta(\eta,1)}
 &\ge\theta\tau^{\frac{N}{\theta}}\int_\tau^\infty\!\int_{\R^N}
       D_R(z,\sigma)\,\di z\,\di\sigma\\
 &\ge\theta\tau^{\frac{N}{\theta}}\int_\tau^\infty\!\int_{\R^N}
       (D_R-D_{R_1})(z,\sigma)\,\di z\,\di\sigma
 \ge\frac{E}{C_2\tau}
 \end{aligned}
\end{equation}
for $E>C_1$, $\eta\in\R^N$, and $\tau\ge\tau_R$ such that
\eqref{eq:R1-target} holds.
In \eqref{eq:R1-order} the first inequality is equivalent to
\eqref{eq:R1-target}, and its right-hand side is independent of $\eta$.
We therefore take $R_1$ proportional to $G_\theta(\eta,1)$.
In view of the last inequality in \eqref{eq:R1-order}, we try
$\tau^{N/\theta}R_1/G_\theta=A/\tau$. More precisely, we put
\begin{equation}\label{eq:variable}
 R_1(\eta,\tau)=A\tau^{-\frac{N}{\theta}-1}G_\theta(\eta,1),
 \quad
 W(\eta,\tau)+R_1(\eta,\tau)
 =\tau^{-\frac{N}{\theta}}\left(c_*+\frac{A}{\tau}\right)G_\theta(\eta,1), \quad (\eta\in\R^N,\,\,\tau>0),
\end{equation}
where $A>0$ is to be determined. Combining \eqref{eq:space-correction}
and \eqref{eq:variable}, we arrive at the following candidate for
$\overline U$ on $\R^N\times(0,\infty)$.
\begin{equation}\label{eq:super}
 \overline U(\eta,\tau)
 =\underbrace{c_*\tau^{-\frac{N}{\theta}}G_\theta(\eta,1)
       \vphantom{\frac{E\tau^{-\frac{N}{\theta}-1}}{(1+|\eta|)^\ell}}}_
       {W(\eta,\tau)}
 \quad+\quad
 \underbrace{\frac{E\tau^{-\frac{N}{\theta}-1}}{(1+|\eta|)^\ell}}_
       {R_0\ \text{to absorb }\eqref{eq:residual}\text{ and }\eqref{eq:perr}}
 \quad+\quad
 \underbrace{A\tau^{-\frac{N}{\theta}-1}G_\theta(\eta,1)
       \vphantom{\frac{E\tau^{-\frac{N}{\theta}-1}}{(1+|\eta|)^\ell}}}_
       {R_1\ \text{to satisfy }\eqref{eq:R1-target}} .
\end{equation}

\subsection{Verification of the supersolution inequality}\label{subsec:verification}

In this subsection we prove that $\overline U$ defined by~\eqref{eq:super}
satisfies the supersolution inequality~\eqref{eq:goal}
for sufficiently small $T>0$.

\begin{proposition}\label{pr:super}\samepage
Let $\kappa=\kappa_*$. There exist $E>0$ and $A>0$ such that,
for all sufficiently small $T>0$, the function $\overline U$ in
\eqref{eq:super} satisfies \eqref{eq:goal} for every $\eta\in\R^N$
and $\tau>\tau_0$.
In particular, the function
\begin{equation}\label{eq:physical-super}
 \overline u(x,t)=t^{-\frac{N}{\theta}}
 \overline U\left(t^{-\frac{1}{\theta}}x,\frac{1}{\theta}\log\frac{1}{t}\right)
 \qquad(x\in\R^N,\ 0<t<T)
\end{equation}
satisfies
\begin{equation}\label{eq:phys}
 [\G(t)\kappa_*\Phi](x)
 +\int_0^t[\G(t-s)\overline u(\cdot,s)^p](x)\,\di s
 \le\overline u(x,t)
\end{equation}
for all $x\in\R^N$ and $0<t<T$.
\end{proposition}

\begin{proof}
Fix $E>C_1$, where $C_1$ is the constant in \eqref{eq:upper}.
By \eqref{eq:kernel-upper} and \eqref{eq:super} we have
\[
 \sup_{\eta\in\R^N}(1+|\eta|)^\ell\tau^{\frac{N}{\theta}}
     (\overline U-W)(\eta,\tau)
 \le \frac{E+CA}{\tau}\to 0\qquad(\tau\to\infty)
\]
for $E>C_1$, $A>0$,
and $\tau>0$,
where $C$ is independent of $E$ and $A$.
Thus, $R=R_0+R_1$ satisfies \eqref{eq:R-small}. In \eqref{eq:R-bound},
 we may take
\[
 \tau_R=\max\left\{\log\frac{1}{r_0},E+CA\right\}
 \quad \mbox{for} \quad E>C_1,\,\,A>0.
\]
In particular, \eqref{eq:after-space} holds for $\eta\in\R^N$ and
$\tau\ge\tau_R$, and \eqref{eq:pmass} holds for $\tau\ge\tau_R$.
The constants $C_1$ and $C_2$ are independent of $E$ and $A$.

By \eqref{eq:variable} and the upper bound in \eqref{eq:pmass} we have
\begin{equation}\label{eq:margin-reduction}
 \begin{aligned}
 &\frac{\tau^{\frac{N}{\theta}}}{G_\theta(\eta,1)}
 \left[R_1(\eta,\tau)-\theta G_\theta(\eta,1)
\int_\tau^\infty\int_{\R^N}D_R(z,\sigma)\,\di z\di\sigma\right]\\
 &=\frac{A}{\tau}-\theta\tau^{\frac{N}{\theta}}
      \int_\tau^\infty\int_{\R^N}D_{R_1}(z,\sigma)\,\di z\di\sigma
      -\theta\tau^{\frac{N}{\theta}}
      \int_\tau^\infty\int_{\R^N}(D_R-D_{R_1})(z,\sigma)\,\di z\di\sigma\\
 &\ge\frac{A}{\tau}-\theta\tau^{\frac{N}{\theta}}
      \int_\tau^\infty\!\int_{\R^N}D_{R_1}(z,\sigma)\,\di z\di\sigma
      -\frac{C_2E}{\tau}
 \end{aligned}
\end{equation}
for $E>C_1$, $A>0$, $\eta\in\R^N$, and $\tau\ge\tau_R$.
Let $E>C_1$, $A>0$, and $\tau\ge\tau_R$.
By \eqref{eq:margin-reduction}, in order to prove
\eqref{eq:R1-target} for all $\eta\in\R^N$,
it suffices to show that
\begin{equation}\label{eq:margin}
 \frac{A}{\tau}-\theta\tau^{\frac{N}{\theta}}
   \int_\tau^\infty\int_{\R^N}D_{R_1}(z,\sigma)\,\di z\di\sigma
 \ge\frac{C_2 E}{\tau}.
\end{equation}
By \eqref{eq:variable}, \eqref{eq:astar}, and $Np=N+\theta$ we have
\begin{equation}\label{eq:mass-R1}
 \begin{aligned}
 \int_{\R^N} D_{R_1}(z,\sigma)\,\di z
 &=\sigma^{-\frac{Np}{\theta}}
   \left[\left(c_*+\frac{A}{\sigma}\right)^p-c_*^p\right]
   \int_{\R^N}G_\theta(z,1)^p\,\di z
=I_\theta\sigma^{-\frac{N}{\theta}-1}
   \left[\left(c_*+\frac{A}{\sigma}\right)^p-c_*^p\right]
 \end{aligned}
\end{equation}
for $A>0$
and $\sigma>0$.
For $\sigma\ge\tau\ge A>0$ and $0\le q\le1$ we have
$0<c_*\le c_*+qA/\sigma\le c_*+1$.
By Taylor's formula and \eqref{eq:root} we obtain
\begin{equation}\label{eq:taylor}
 \begin{aligned}
 &\theta I_\theta
 \left[\left(c_*+\frac{A}{\sigma}\right)^p-c_*^p\right]
 -\underbrace{\theta pI_\theta c_*^{p-1}}_{=\,\frac{N}{\theta}}\frac{A}{\sigma}
 =\theta p(p-1)I_\theta\frac{A^2}{\sigma^2}
       \int_0^1(1-q)\left(c_*+q\frac{A}{\sigma}\right)^{p-2}\,\di q
 \lesssim \frac{A^2}{\sigma^2}
 \end{aligned}
\end{equation}
for $\sigma\ge\tau\ge A>0$.
Here, we used $\max_{c_*\le s\le c_*+1}s^{p-2}<\infty$ for all $p>1$,
including $1<p<2$.
Multiplying \eqref{eq:mass-R1} by $\theta\tau^{N/\theta}$, integrating
over $(\tau,\infty)$ and using \eqref{eq:taylor}, we obtain
\begin{equation}\label{eq:gain}
 \begin{aligned}
 \theta\tau^{\frac{N}{\theta}}
   \int_\tau^\infty\int_{\R^N}D_{R_1}(z,\sigma)\,\di z\di\sigma
 &\le\frac{NA}{\theta}\tau^{\frac{N}{\theta}}
          \int_\tau^\infty\sigma^{-\frac{N}{\theta}-2}\,\di\sigma
     +CA^2\tau^{\frac{N}{\theta}}
          \int_\tau^\infty\sigma^{-\frac{N}{\theta}-3}\,\di\sigma\\
 &\quad=\frac{N}{N+\theta}\frac{A}{\tau}
       +\frac{C\theta}{N+2\theta}\frac{A^2}{\tau^2}
 \end{aligned}
\end{equation}
for $\tau\ge A>0$.
By \eqref{eq:gain} we obtain
\begin{equation}\label{eq:critical}
 \begin{aligned}
 &\frac{A}{\tau}-\theta\tau^{\frac{N}{\theta}}
     \int_\tau^\infty\!\int_{\R^N}D_{R_1}(z,\sigma)\,\di z\di\sigma
\ge\left(1-\frac{N}{N+\theta}\right)\frac{A}{\tau}
               -C_3\frac{A^2}{\tau^2}
 =\frac{1}{\tau}\left(\frac{\theta A}{N+\theta}
                  -\frac{C_3 A^2}{\tau}\right)
 \end{aligned}
\end{equation}
for all $\tau\ge A>0$,
where $C_3>0$ is independent of $A$ and $E$.

With $E>C_1$ fixed, choose $A>0$ so large that
\begin{equation}\label{eq:choose-A}
 \frac{\theta A}{N+\theta}>C_2E .
\end{equation}
Fix $E$ and $A$ as above. By \eqref{eq:time-range} and \eqref{eq:choose-A},
\[
 \tau_0=\frac{1}{\theta}\log\frac{1}{T}\to \infty
 \quad (T\to0^+),\qquad
 \frac{\theta A}{N+\theta}-C_2E>0 .
\]
We now take $T>0$ so small that
\begin{equation}\label{eq:choose-T}
 \tau_0\ge\max\{\tau_R,A\},\qquad
 \frac{C_3A^2}{\tau_0}=\frac{\theta C_3A^2}{\log\frac{1}{T}}
 \le\frac{\theta A}{N+\theta}-C_2E .
\end{equation}
By \eqref{eq:choose-T} we obtain
\[
 \frac{1}{\tau}\left(\frac{\theta A}{N+\theta}-\frac{C_3A^2}{\tau}\right)
 \ge\frac{1}{\tau}\left(\frac{\theta A}{N+\theta}-\frac{C_3A^2}{\tau_0}\right)
 \ge\frac{C_2E}{\tau}
\]
for all $\tau\ge\tau_0$.
Thus, by \eqref{eq:critical} we obtain \eqref{eq:margin} for every
$\tau\ge\tau_0$. Substituting \eqref{eq:critical} in
\eqref{eq:margin-reduction} and applying \eqref{eq:after-space}
and \eqref{eq:choose-T}, we obtain
\[
 \begin{aligned}
 &\cF[\overline U](\eta,\tau)-\overline U(\eta,\tau)
 \le-\frac{(E-C_1)\tau^{-\frac{N}{\theta}-1}}{(1+|\eta|)^\ell}
  -\tau^{-\frac{N}{\theta}-1}G_\theta(\eta,1)
      \left[\frac{\theta A}{N+\theta}-C_2E-\frac{C_3A^2}{\tau}\right]
 \le0 
 \end{aligned}
\]
for $\eta\in\R^N$ and $\tau\ge\tau_0$.
Finally, fix $x\in\R^N$ and $t\in(0,T)$. 
By \eqref{eq:vars}, \eqref{eq:scale},
\eqref{eq:measure}, \eqref{eq:F}, and \eqref{eq:physical-super} we obtain
\[
 \begin{aligned}
 &t^{\frac{N}{\theta}}\left\{
 \overline u(x,t)-[\G(t)\kappa_*\Phi](x)
 -\int_0^t[\G(t-s)\overline u(\cdot,s)^p](x)\,\di s
 \right\}
 =\overline U(\eta,\tau)-\cF[\overline U](\eta,\tau)
 \ge0,
 \end{aligned}
\]
where we used \eqref{eq:goal} in the last inequality.
This proves \eqref{eq:phys}.
\end{proof}

\begin{remark}
In \eqref{eq:residual} we used the order $\tau^{-N/\theta-1}$
of the error in \eqref{eq:linear}. We cannot obtain this order from
$u_0(z)/(\kappa_*\Phi(z))\to1$ as $z\to0$ alone.
Indeed, put
\[
 u_0(z)=
 \begin{cases}
 \kappa_*\Phi(z)\left(1+\left[\displaystyle{\log\frac{1}{|z|}}\right]^{-\frac{1}{2}}\right)
   &(0<|z|<r_0),\\
 0&\text{otherwise}.
 \end{cases}
\]
Then $u_0(z)/(\kappa_*\Phi(z))\to1$ as $z\to0$.
For $\tau\ge\log(1/r_0)$, putting $\xi=\log(1/|z|)$ and using
\eqref{eq:data}, we obtain
\begin{equation}\label{eq:perturbed-mass}
 \begin{aligned}
 &\int_{\R^N}G_\theta(-e^\tau z,1)(u_0(z)-\kappa_*\Phi(z))\,\di z\\
 &\ge \min_{|z|\le1}G_\theta(z,1)
      \int_{|z|<e^{-\tau}}(u_0(z)-\kappa_*\Phi(z))\,\di z\\
 &=\omega_{N-1}\kappa_*\min_{|z|\le1}G_\theta(z,1)
   \int_\tau^\infty\xi^{-\frac{N}{\theta}-\frac{3}{2}}\,\di\xi
 =\frac{\omega_{N-1}\kappa_*\min_{|z|\le1}G_\theta(z,1)}
         {\frac{N}{\theta}+\frac{1}{2}}\,\tau^{-\frac{N}{\theta}-\frac{1}{2}} .
 \end{aligned}
\end{equation}
Thus, by \eqref{eq:linear} and \eqref{eq:perturbed-mass}, for
$\tau\ge\log(1/r_0)$ we have, with some $c>0$,
\[
 \tau^{\frac{N}{\theta}+1}\left[
 \int_{\R^N}G_\theta(-e^\tau z,1)u_0(z)\,\di z
 -\frac{\theta\omega_{N-1}\kappa_*}{N}\tau^{-\frac{N}{\theta}}G_\theta(0,1)
 \right]\ge c\tau^{\frac{1}{2}}-C\to\infty
 \quad(\tau\to\infty).
\]
This concerns only the error estimate for the linear term.
\end{remark}

\section{Proof of Theorem~\ref{th:main}}\label{sec:main-proof}

\begin{proof}
By Proposition~\ref{pr:necessary}, if problem \eqref{eq:pde} is locally
solvable with initial data \eqref{eq:data}, then $0\le\kappa\le\kappa_*$.
Conversely, let $T>0$ be sufficiently small as in
Proposition~\ref{pr:super}. By \eqref{eq:phys} and Lemma~\ref{lm:iteration}
with $\mu=\kappa_*\Phi$ and $v=\overline u$, we obtain a minimal solution $u_{\kappa_*}$
such that $0\le u_{\kappa_*}\le\overline u$ almost everywhere in
$\R^N\times(0,T)$. By \eqref{eq:data}, $\kappa\Phi(x)\le \kappa_*\Phi(x)$
for all $x\in\R^N\setminus\{0\}$ and $0\le\kappa\le\kappa_*$. Thus, by \eqref{eq:solution} we have
\begin{equation}\label{eq:ordered}
 \begin{aligned}
 &[\G(t)\kappa\Phi](x)+\int_0^t [\G(t-s)u_{\kappa_*}(\cdot,s)^p](x)\,\di s\\
 &\le [\G(t)\kappa_*\Phi](x)+\int_0^t [\G(t-s)u_{\kappa_*}(\cdot,s)^p](x)\,\di s
 =u_{\kappa_*}(x,t)
 \end{aligned}
\end{equation}
for each $0\le\kappa\le\kappa_*$ and a.a.
$(x,t)\in\R^N\times(0,T)$.
By \eqref{eq:ordered} and Lemma~\ref{lm:iteration} with $\mu=\kappa\Phi$
and $v=u_{\kappa_*}$,
we obtain a minimal solution $u_\kappa$ satisfying
\begin{equation}\label{eq:comparison}
 0\le u_\kappa\le u_{\kappa_*}\le\overline u
 \quad\text{for a.a. }(x,t)\in\R^N\times(0,T)\qquad(0\le\kappa\le\kappa_*).
\end{equation}

It remains to prove \eqref{eq:trace} for $u_\kappa$.
Since $\ell<N$ in \eqref{eq:weight}, the term $R_0$ in \eqref{eq:super}
is not integrable in $\eta$ for any $\tau>0$. We estimate $u_\kappa^p$ by $\overline u^p$.
Putting $y=s^{1/\theta}z$ and $s=e^{-\theta\sigma}$, we have
\[
 \sigma=\frac{1}{\theta}\log\frac{1}{s}
 >\tau=\frac{1}{\theta}\log\frac{1}{t}
 >\tau_0=\frac{1}{\theta}\log\frac{1}{T}\ge\tau_R 
\]
for $0<s<t<T$.
By \eqref{eq:comparison}, \eqref{eq:physical-super} and \eqref{eq:measure},
using \eqref{eq:power} for $\overline U=W+R$ and integrating in $\sigma$
as in \eqref{eq:time}, we obtain
\begin{equation}\label{eq:source}
 \begin{aligned}
 \int_0^t\!\int_{\R^N}u_\kappa(y,s)^p\,\di y\,\di s
 &\le \int_0^t\!\int_{\R^N}\overline u(y,s)^p\,\di y\,\di s
 =\int_0^t\!\int_{\R^N}\overline U(z,\sigma)^p\,\di z\,\frac{\di s}{s}\\
 &=\theta\int_\tau^\infty\!\int_{\R^N}\overline U(z,\sigma)^p\,\di z\,\di\sigma
 \lesssim \int_\tau^\infty \sigma^{-\frac{N}{\theta}-1}\,\di\sigma
       \int_{\R^N}\frac{\di z}{(1+|z|)^{\ell p}}
 \lesssim \tau^{-\frac{N}{\theta}}
 \end{aligned}
\end{equation}
for $0\le\kappa\le\kappa_*$ and $0<t<T$ with $\tau=\theta^{-1}\log(1/t)$,
where $\ell p=N+\theta/2>N$ for $0<\theta\le2$ by \eqref{eq:weight}.

We now take the right-hand side of \eqref{eq:solution} as the representative
of $u_\kappa$. Since $u_\kappa^p$ is integrable on $\R^N\times(0,t)$
for all $0<t<T$ by \eqref{eq:source}, we obtain by Tonelli's theorem
and \eqref{eq:kernel-mass}
\begin{equation}\label{eq:trace-nonlinear}
 \begin{aligned}
 \|u_\kappa(\cdot,t)-\G(t)\kappa\Phi\|_{L^1(\R^N)}
 &=\int_0^t\!\int_{\R^N}u_\kappa(y,s)^p
       \left(\int_{\R^N}G_\theta(x-y,t-s)\,\di x\right)\di y\,\di s\\
 &=\int_0^t\!\int_{\R^N}u_\kappa(y,s)^p\,\di y\,\di s
 \lesssim \tau^{-\frac{N}{\theta}},
 \qquad \tau=\frac{1}{\theta}\log\frac{1}{t},
 \end{aligned}
\end{equation}
for $0\le\kappa\le\kappa_*$ and all $0<t<T$.
In particular, $u_\kappa(\cdot,t)\in L^1(\R^N)$ for all $0<t<T$.

For $\kappa\ge0$ and $t>0$, putting $z=x-t^{1/\theta}\eta$
and using \eqref{eq:self} and \eqref{eq:kernel-mass}, we have, in $L^1(\R^N)$,
\[
 \G(t)\kappa\Phi-\kappa\Phi
 =\int_{\R^N}G_\theta(\eta,1)
     [\kappa\Phi(\cdot-t^{\frac{1}{\theta}}\eta)-\kappa\Phi]\,\di\eta .
\]
By \eqref{eq:mass} and the continuity of translations in $L^1(\R^N)$,
\[
 \begin{aligned}
 &\|\kappa\Phi(\cdot-t^{\frac{1}{\theta}}\eta)-\kappa\Phi\|_{L^1(\R^N)}
       \to 0\qquad(t\to0^+),\\
 &G_\theta(\eta,1)\|\kappa\Phi(\cdot-t^{\frac{1}{\theta}}\eta)-\kappa\Phi\|_{L^1(\R^N)}
 \le 2G_\theta(\eta,1)\|\kappa\Phi\|_{L^1(\R^N)}\qquad(t>0),
 \end{aligned}
\]
for $\kappa\ge0$ and $\eta\in\R^N$.
Hence, by \eqref{eq:kernel-mass} and the dominated convergence theorem  we obtain
\begin{equation}\label{eq:trace-linear}
 \|\G(t)\kappa\Phi-\kappa\Phi\|_{L^1(\R^N)}
 \le\int_{\R^N}G_\theta(\eta,1)
       \|\kappa\Phi(\cdot-t^{\frac{1}{\theta}}\eta)-\kappa\Phi\|_{L^1(\R^N)}\,\di\eta
 \to 0\qquad(t\to0^+)
\end{equation}
for $\kappa\ge0$ and $t>0$.
By \eqref{eq:trace-nonlinear} and \eqref{eq:trace-linear},
\[
 \begin{aligned}
 \|u_\kappa(\cdot,t)-\kappa\Phi\|_{L^1(\R^N)}
 &\le \|u_\kappa(\cdot,t)-\G(t)\kappa\Phi\|_{L^1(\R^N)}
             +\|\G(t)\kappa\Phi-\kappa\Phi\|_{L^1(\R^N)}\\
 &\lesssim \tau^{-\frac{N}{\theta}}+\|\G(t)\kappa\Phi-\kappa\Phi\|_{L^1(\R^N)}
 \to 0\qquad(t\to0^+).
 \end{aligned}
\]
for $0\le\kappa\le\kappa_*$ and $0<t<T$ with $\tau=\theta^{-1}\log(1/t)$.
This completes the proof of Theorem~\ref{th:main}.
\end{proof}

\medskip

\noindent
{\bf Acknowledgment.}
K. H. was supported in part by Fukuoka University (Grant No. GW2606).
\par\smallskip\noindent
{\bf Data availability.}
No data were generated or analyzed in this study.
\par\smallskip\noindent
{\bf Conflict of interest.}
The author declares no conflict of interest.
\par\smallskip\noindent
{\bf AI usage disclosure.}
The author used ChatGPT (OpenAI) for literature searches, mathematical
discussion, checks of intermediate arguments and calculations, and
language editing. The author independently checked and approved all
statements, proofs, references, and conclusions, and takes full
responsibility for the manuscript.

\end{document}